\documentclass[11pt]{amsart}

\usepackage{geometry}
\usepackage{caption}
\usepackage{amsmath,amsthm}
\usepackage{amssymb,amsfonts}
\usepackage{bbm}
\usepackage[colorlinks=true, linkcolor=blue, citecolor=blue, urlcolor=blue]{hyperref}
\usepackage{graphicx}
\usepackage{enumerate}
\usepackage{float}
\usepackage{natbib}
\usepackage{xcolor}
\usepackage{cleveref}

\Crefname{assumption}{Assumption}{Assumptions}

\newtheorem{theorem}{Theorem}[section]
\newtheorem{corollary}[theorem]{Corollary}
\newtheorem{lemma}[theorem]{Lemma}
\newtheorem{proposition}[theorem]{Proposition}

\newtheorem{assumption}[theorem]{Assumption}
\newtheorem{remark}[theorem]{Remark}

\newcommand{\Exp}{\operatornamewithlimits{Exp}}
\newcommand{\Erlang}{\operatornamewithlimits{Erlang}}
\newcommand{\Var}{\mathrm{Var}}

\title[Erlangization of Exercise Opportunities in Optimal Stopping]{Erlangization of Exercise Opportunities in Optimal Stopping}

\author[Saarinen]{Harto Saarinen}
\author[Taipale]{Tarmo Taipale}

\address{H.~Saarinen: Department of Economics, Turku School of Economics, University of Turku, FI-20014 Turun yliopisto, Finland}
\email{\href{mailto:hoasaa@utu.fi}{hoasaa@utu.fi}}

\address{T.~Taipale: Department of Mathematics and Statistics, University of Turku, FI-20014 Turun yliopisto, Finland}
\email{\href{mailto:tarmo.j.taipale@utu.fi}{tarmo.j.taipale@utu.fi}}

\date{\today}

\numberwithin{equation}{section}

\begin{document}

\begin{abstract}
    We study an optimal stopping problem where an agent observes a multi-dimensional Markov process, but may stop only at randomly arriving exercise opportunities. The waiting times between these opportunities are taken to be independent and Erlang-distributed. We characterize the value function recursively over the phases of the Erlang distribution, and show that it is optimal to stop at an opportunity if the process lies in a stopping region. Based on the recursive nature of the problem, we propose a numerical algorithm extending the Poisson optional stopping times (POST) method to Erlang-distributed opportunities. Importantly, we prove that the value of the Erlang problem converges to the value of a problem with fixed exercise intervals as the number of phases tends to infinity and the mean waiting time is fixed. This Erlangization provides a tractable approximation for time-inhomogeneous problems with fixed exercise intervals, such as perpetual Bermudan options.  
\end{abstract}

\maketitle

\noindent
\textbf{Keywords:} Optimal stopping; Erlangization; Poisson stopping; resolvent operator; Bermudan option.

\noindent
\textbf{MSC 2020}: 60G40, 60J25, 60J35, 60J60.

\section{Introduction}

In the classical setting of optimal stopping (see, e.g., \cite{PeskirShiryaev2006}), the agent may stop the underlying process at any time she wishes. However, in many applications the opportunities to act are constrained. For example, assets can be sold only when buyers are available, a firm may invest only after the decision has been approved by its board or a Bermudan option can be exercised only on a prespecified set of dates. In these examples the agent can follow the state continuously, but she can stop only at a restricted set of times. At each stopping opportunity this leads to a natural trade-off: the agent weighs the current payoff against waiting for a better state, knowing that the next opportunity may be far away.

A tractable way to model such restrictions is to let the opportunities arrive at the jump times of an independent Poisson process. Due to the memorylessness property, the problem then remains time-homogeneous and Markovian. However, the exponential waiting times have a high variance and it might be essential to require the opportunities to arrive more regularly. On the other hand, if the opportunities arrive at fixed times, the value depends on the time remaining until the next opportunity, and the problem becomes time-inhomogeneous. For these reasons, we analyze a problem in between these two cases, and allow the agent to stop only at every $n$-th jump $T_n < T_{2n} < \cdots$ of a Poisson process $N$ with intensity $\lambda > 0$. More precisely, we consider a strong Markov process $X$ on $\mathbb{R}^d$, which is independent of $N$. The waiting times between consecutive opportunities are then independent and $\Erlang(n,\lambda)$-distributed, and for a payoff $g$ and a discount rate $r > 0$ the agent solves
\begin{equation*}
    V_n(x) = \sup_{\tau} \mathbb{E}_x \big[ e^{-r\tau} g(X_\tau) \big],
\end{equation*}
where the supremum is taken over stopping times with values in $\{T_n, T_{2n}, \dots\} \cup \{\infty\}$. This formulation is convenient in two aspects. Firstly, it keeps most of the tractability of the Poisson problem by augmenting the state space by a finite-valued phase variable that tracks the number of remaining jumps of $N$ before the next exercise opportunity. For $n = 1$ we recover the Poisson stopping problem, where each jump is a stopping opportunity. Secondly, if we choose the rate $\lambda = n/t_0$, the waiting times have mean $t_0$ and variance $t_0^2/n$. Then intuitively as $n \to \infty$ the variance of the waiting times vanishes and the opportunities approach the fixed times $t_0, 2t_0, \dots$. In fact, the Erlang distribution is a natural choice to approximate fixed times, since among all phase-type distributions with a given number of phases and fixed mean it is the one with the least variance \cite{AldousShepp1987}. We refer to this approximation as Erlangization of the exercise opportunities.

The Poissonian optimal stopping problem ($n=1$ above) was introduced in \cite{DupuisWang2002} and has since been studied in a one-dimensional setting in \cite{GuoLiu2005, Lempa2012, HobsonZeng2020, Hobson2021, HobsonZeng2022, AlvarezLempaSaarinenSillanpaa2024, LempaSaarinenSillanpaa2026}. In multiple dimensions, \cite{Lange2020} developed the Poisson optional stopping times (POST) method to compute the value of the Poisson stopping problem as the limit of the values of problems with finitely many Poisson opportunities. 

Erlang-distributed decision times have been used to approximate periodic dividend payments \cite{AlbrecherCheungThonhauser2011, AvanziTuWong2018} and constant refraction times in optimal multiple stopping \cite{LeungYamazakiZhang2015}. In the dividend problem, the authors in \cite{AlbrecherCheungThonhauser2011} introduced random observation times at which dividends can be paid and \cite{AvanziTuWong2018} studied optimal dividends when the times between dividend decisions are $\Erlang(2)$-distributed. A more general setting is considered in \cite{MenaldiRobin2016, JassoFuentesVasquezRojas2025}, where general independent and identically distributed inter-arrival times and a wide range of Markov processes are studied. Finally, replacing a deterministic time by an Erlang-distributed one is known as Canadization or Erlangization \cite{Carr1998, AsmussenAvramUsabel2002, BouchardElKarouiTouzi2005, RamaswamiWoolfordStanford2008}. In \cite{Carr1998} the maturity of an American option is randomized to obtain a semi-explicit approximation of its value, and in \cite{BouchardElKarouiTouzi2005}, the authors extended this randomization to general stochastic control problems and proved its convergence. In applied probability, \cite{AsmussenAvramUsabel2002} approximated finite-horizon ruin probabilities using Erlang distributed horizons, and \cite{RamaswamiWoolfordStanford2008} developed a similar method for Markovian fluid flows. In contrast to Canadization, where the time horizon is randomized, we randomize the gaps between consecutive stopping opportunities, similarly to the periodic dividend problems mentioned above.

Problems with fixed exercise intervals are well known in mathematical finance in the form of Bermudan options, see, e.g., \cite{Schweizer2002, BoyarchenkoLevendorskii2002}. However, unlike for the perpetual American option, no simple closed-form formula for the perpetual Bermudan option seems to be available even in the Black--Scholes model \cite{MuroiYamada2006, PhelanMarazzinaGermano2020}. Multi-dimensional problems with finitely many exercise dates are typically solved by simulation or quantization methods, see \cite{LongstaffSchwartz2001, BallyPages2003}. Fixed decision times also appear outside finance. For instance, \cite{Dayanik2010} studied the Wiener disorder problem when the process is observed only at fixed discrete time epochs. Such examples illustrate the time-inhomogeneity that the Erlangization approach avoids.

Our contribution is fourfold. First, we solve the multi-dimensional Erlang stopping problem for a general strong Markov process on $\mathbb{R}^d$ with a Feller continuous semigroup. Our approach relies on a harmonic function technique similar to \cite{BeibelLerche1997, ChristensenIrle2011} and characterizes the solution using the resolvent of the semigroup. In particular, we show that it is optimal to stop at the first opportunity at which $X$ lies in the closed stopping set $\{g \geq V_n\}$. Second, since $n = 1$ is included as a special case, our results also cover the multi-dimensional Poisson stopping problem, and to our knowledge many of our results are new in that setting as well. Third, we extend the numerical POST method of \cite{Lange2020}: our method covers the more general Erlang times between the stopping opportunities and provides new sufficient conditions for the geometric convergence rate of the method. Fourth, we show that with $\lambda = n/t_0$ the value of the Erlang problem converges, as $n \to \infty$, to the value of the problem with opportunities at fixed intervals of length $t_0$. Since the problem with fixed opportunity times is time-dependent, while the Erlang problem only adds a finite phase variable, this provides a tractable approximation. Finally, we illustrate our results with a Bermudan style exchange option \cite{McDonaldSiegel1986}, for which the agent exercises at a lower threshold than in the unconstrained problem.

The paper is organized as follows. \Cref{Section: Framework} presents the setup and the Erlang stopping problem. \Cref{Section: FiniteHorizon} treats problems with finitely many opportunities, and \Cref{Section: InfiniteHorizon} then solves the infinite-horizon problem and presents the numerical algorithm. \Cref{Section: Erlangization} establishes the convergence to the problem with fixed intervals, and \Cref{Section: Example} illustrates the results.

\section{Framework} \label{Section: Framework}
 
\subsection{Probabilistic setup} \label{Subsec: Setup}
 
Let $(\Omega, \mathcal{F}, \mathbb{F}, \mathbb{P})$ be a complete filtered probability space whose filtration $\mathbb{F} = (\mathcal{F}_t)_{t \geq 0}$ satisfies the usual conditions. We assume that $\mathbb{F}$ is generated by the state process $X$ introduced below and a Poisson process $N = (N_t)_{t \geq 0}$ of intensity $\lambda > 0$.
 
Denote by $(T_i)_{i \geq 0}$ the jump times of $N$, so that $0 =: T_0 < T_1 < T_2 < \cdots, \, \lim_{i \to \infty} T_i = \infty, \, \mathbb{P}\text{-a.s.}$ The inter-arrival times $U_i := T_i - T_{i-1}$, $i \geq 1$, are independent and identically $\Exp(\lambda)$-distributed with mean $1/\lambda$, and consequently $T_i \sim \Erlang(i,\lambda)$ for every $i \geq 1$, with density
\begin{equation*}
    p_{T_i}(t) = \frac{\lambda^i t^{i-1}}{(i-1)!}\,e^{-\lambda t}, \quad t > 0.
\end{equation*}

For the state dynamics, we assume that the state process $X$ is a time-homogeneous and right-continuous strong Markov process defined on $(\Omega, \mathcal{F}, \mathbb{F}, \mathbb{P})$ and taking values in $\mathbb{R}^d$. Moreover, we assume that $X$ and $N$ are independent. As usual, $\mathbb{P}_x$ denotes the law of $X$ started at $x$ and $\mathbb{E}_x$ the corresponding expectation. The transition semigroup $(P_t)_{t\geq0}$ of $X$ is 
\begin{equation} \label{Eq: Semigroup}
    P_t f(x) := \mathbb{E}_x\big[ f(X_t) \big], \quad t \geq 0, 
\end{equation}
for every Borel $f$ for which the expectation is well-defined. We make the following additional assumption.

\begin{assumption}\label{Ass:Feller}
    The transition semigroup \eqref{Eq: Semigroup} satisfies the property
    \begin{align}\label{Eq:Feller}
    \text{for each $t \geq 0$ and $f \in C_b(\mathbb{R}^d)$, the function $P_tf$ is continuous.}
\end{align} 
\end{assumption}
By the definition of weak convergence, the condition \eqref{Eq:Feller} is equivalent to the weak continuity of the law of the process $X$ with respect to the initial state $x$, that is, 
\begin{align}\label{Eq:FellerEquiv}
    \text{the function $x \mapsto \mathbb{P}_x \circ X_t^{-1}$ is weakly continuous for each fixed $t$.}
\end{align} 
The condition \eqref{Eq:Feller} has various names in the literature: in \cite{RogersWilliamsI} it is called the \emph{Feller property of the transition function} whereas in \cite{OksendalSDE} it is called the \emph{Feller continuity of the process $X$}. We adopt the terminology of \cite{OksendalSDE} and refer to \eqref{Eq:Feller}, or equivalently to \eqref{Eq:FellerEquiv}, simply as Feller continuity. \Cref{Ass:Feller} is not particularly strict. For instance, we know by \cite[Lemma 8.1.4]{OksendalSDE} that strong solutions of It\^{o}-equations driven by Brownian motion satisfy \eqref{Eq:Feller}. We will study this case in more detail in \Cref{Subsec: EPOST}.

The \emph{infinitesimal generator} $\mathcal{A}$ of the semigroup $(P_t)_{t\geq0}$ is defined as
\begin{align}\label{EQ:InfitesimalGenerator}
    (\mathcal{A}f)(x) = \lim_{t \downarrow 0} \frac{P_tf(x)-f(x)}{t};
\end{align}
the domain $\mathcal{D}(\mathcal{A})$ is the set of functions for which the limit \eqref{EQ:InfitesimalGenerator} exists for all $x\in\mathbb{R}^d$. Let $\mathcal{L}^1_r$ denote the set of Borel functions $f: \mathbb{R}^d \to \mathbb{R}$ that satisfy $\mathbb{E}_x\left[ \int_0^\infty e^{-rt}|f(X_t)|dt\right] < \infty$ for all $x \in \mathbb{R}^d$. The \emph{resolvent operator} $(R_r)_{r>0}$  is defined for any $f \in \mathcal{L}_r^1$ as
\begin{align}\label{Eq:ResolventDefinition}
    (R_r f)(x) = \mathbb{E}_x \left[ \int_0^{\infty} e^{-rt} f(X_t)\,dt \right].
\end{align}
 
\subsection{The Erlang stopping problem} \label{Subsec: Problem}
 
We now formulate the constrained stopping problem. The agent observes $X$ continuously, but may act only at every $n$-th jump of $N$, that is, at the times $T_n < T_{2n} < T_{3n} < \cdots,$ so that the gaps between consecutive opportunities are independent $\Erlang(n,\lambda)$ random variables. More generally, for $m \in \{1,\dots,n\}$ we consider an agent whose next opportunity is $m$ jumps away, so that the opportunities are $T_m < T_{m+n} < T_{m+2n} < \cdots.$ We call $m$ the \emph{phase} and throughout denote by $n$ the total number of these phases. Since the inter-arrival times are exponential and hence memoryless, the phase carries all the timing information that is relevant: in phase $m$ the time to the next opportunity is $\Erlang(m,\lambda)$-distributed and independent of $X$. We write $m = 0$ for the phase in which an opportunity is available immediately and assume that each time an opportunity has passed the phase resets to $n$.

\begin{remark} \label{Remark: Markov}
    To keep the problem Markovian the state space is augmented by an additional variable recording how many exponential phases (jumps of $N$) remain before the next opportunity. For $m \in \{1,\dots,n\}$ let $J^m_t := \min \{ m + in - N_t : i \in \mathbb{N}_0,\ T_{m+in} > t \}.$ Since $T_j > t$ if and only if $N_t < j$, $J^m_t$ is the number of jumps of $N$ remaining strictly after $t$ until the first opportunity $T_{m+in}$. As $J^m$ is a Borel function of $N_t$ and $\mathbb{F}$ stopping times $T_{m+in}$, it is $\mathbb{F}$-adapted. Moreover, it satisfies $J^m_0 = m$, decreases by one at each jump of $N$, and is reset from $1$ to $n$ at each opportunity. Hence it is a Markov chain on $\{1,\dots,n\}$ and independent of $X$. The pair $(X_t, J^m_t)$ is then a strong Markov process on $\mathbb{R}^d \times \{1,\dots,n\}$. In phase $m = 0$ the opportunities are $0 < T_n < T_{2n} < \cdots$, so after the immediate opportunity at time $0$ the clock coincides with $J^n$.
\end{remark}

Write $\mathcal{T}$ for the family of all $\mathbb{F}$-stopping times with values in $[0,\infty]$, where $\tau = \infty$ means that the agent never stops. For any Borel $f$ we use throughout the convention that the agent receives no payoff if she waits arbitrarily long. In other words,
\begin{equation} \label{Eq: Convention}
    e^{-r\tau} f(X_\tau) := 0 \quad \text{on } \{\tau = \infty\},
\end{equation}
where $r > 0$ is a constant \emph{discount rate}. The set of admissible stopping times is then
\begin{equation} \label{Eq: Tm}
    \mathcal{T}_m := \Big\{ \tau \in \mathcal{T}: \tau(\omega) \in \{T_{m+in}(\omega) : i \in \mathbb{N}_0\} \cup \{\infty\}  \text{ for every } \omega \in \Omega \Big\},
\end{equation}
where $m \in \{0, 1, \dots, n\}$.
 
Let $g : \mathbb{R}^d \to \mathbb{R}$ be a Borel function, which we call the \emph{payoff}. The value function of the infinite-horizon $\Erlang(n,\lambda)$-stopping problem in phase $m$ is then defined as
\begin{equation} \label{Eq: Vm}
    V_m(x) := \sup_{\tau \in \mathcal{T}_m} \mathbb{E}_x \left[ e^{-r\tau} g(X_\tau) \right], \quad x \in \mathbb{R}^d .
\end{equation}
 
Two benchmark cases of the problem in \eqref{Eq: Vm} are of interest. For $n = 1$ every jump of $N$ is an opportunity and the problem is then the Poisson stopping problem considered for example in \cite{DupuisWang2002, Lempa2012, Lange2020, Hobson2021, AlvarezLempaSaarinenSillanpaa2024}. On the other hand, since $\mathcal{T}_m \subset \mathcal{T}$ we always have $V_m \le V^{*}$, where $V^{*}(x) = \sup_{\tau \in \mathcal{T}}\mathbb{E}_x[e^{-r\tau}g(X_\tau)]$ is the value of the unconstrained classical problem, see e.g. \cite{PeskirShiryaev2006}.

\begin{assumption}\label{Ass: Payoff}
    The payoff function $g \in \mathcal{L}_r^1$ is continuous and there exists $x_0$ such that $g(x_0)>0$. Moreover, there exists a continuous $h: \mathbb{R}^d \to (0,\infty)$ such that 
    \begin{enumerate}[\rm (i)]
        \item $\big(e^{-rt} h(X_t)\big)_{t \geq 0}$ is a $\mathbb{P}_x$-martingale for every $x \in \mathbb{R}^d$;
        \item $\sup_{x \in \mathbb{R}^d} \frac{|g(x)|}{h(x)} < \infty$.
    \end{enumerate}
\end{assumption}

The integrability assumption $g \in \mathcal{L}_r^1$ says (by \Cref{Lemma: ResolventProp}(i) and \eqref{Eq: RinftyBound} below) that $$\lambda(R_r |g|)(x)=\mathbb E_x \Big[ \sum_{i \geq 1}e^{-rT_i} |g(X_{T_i})| \Big] < \infty.$$ In other words, exercising at any opportunity yields a finite expected payoff. The conditions (i) and (ii) are classical in the optimal stopping literature to factorize the discounted payoff to apply martingale techniques \cite{BeibelLerche1997, DayanikKaratzas2003, LercheUrusov2007, ChristensenIrle2011, Lempa2012}. These conditions essentially mean that the payoff function $g$ cannot grow too fast, even though it can be unbounded.

Following these approaches, we can show that the value function in \eqref{Eq: Vm} is finite. Optional sampling gives $h(x) = \mathbb{E}_x[e^{-r\tau} h(X_\tau)]$ for every bounded $\tau$, and applying Fatou's lemma to $\mathbb{E}_x \big[e^{-r(\tau \wedge t)} h(X_{\tau \wedge t})\big] = h(x)$ yields
\begin{equation} \label{Eq: hSupermartingale}
    \mathbb{E}_x\big[e^{-r\tau}h(X_\tau)\big] \leq h(x) \quad \text{for every } \tau \in \mathcal{T},
\end{equation}
where we also use the convention \eqref{Eq: Convention}. Combining \eqref{Eq: hSupermartingale} with \Cref{Ass: Payoff}(ii) yields for every $\tau \in \mathcal{T}$ that
\begin{equation}
    \mathbb{E}_x\big[e^{-r\tau} |g(X_\tau)| \big] \leq  \mathbb{E}_x \big[e^{-r\tau} h(X_\tau) \big] \sup_y \frac{|g(y)|}{h(y)} \leq  h(x) \sup_y \frac{|g(y)|}{h(y)} < \infty.
\end{equation}
Hence, $|V_m(x)| < \infty$ for every $x$ and every $m$.

\begin{remark} \label{Remark: NonnegPayoff}
    Since $\infty \in \mathcal{T}_m$ and $g^{+} = g \vee 0$ also satisfies our \Cref{Ass: Payoff}, replacing $g$ by $g^+$ does not change any of the value functions \eqref{Eq: Vm}. Indeed $\mathbb{E}_x[e^{-r\tau}g(X_\tau)] \leq \mathbb{E}_x[e^{-r\tau}g^{+}(X_\tau)]$ for every $\tau$, while conversely $\tilde\tau := \tau \mathbbm{1}_{\{g(X_\tau) \geq 0\}} + \infty\,\mathbbm{1}_{\{g(X_\tau)<0\}}$ belongs to $\mathcal{T}_m$ and attains the same expected payoff. We therefore assume throughout, without loss of generality, that $g \geq 0$.
\end{remark}

\begin{assumption} \label{Ass: Nontrivial}
There exists $\hat{x} \in \mathbb{R}^d$ such that
    \begin{equation*}
        g(\hat{x}) < \mathbb{E}_{\hat{x}} \left[e^{-r T_n} g(X_{T_n}) \right].
    \end{equation*}
\end{assumption}

\Cref{Ass: Nontrivial} says that waiting one full Erlang cycle and then taking the payoff is preferable to immediate exercise at some states. Conversely, if the inequality fails everywhere, it is easy to deduce that it is always optimal to stop at the first available opportunity. On the other hand, the assumption $g \in \mathcal{L}_r^1$ in \Cref{Ass: Payoff} guarantees that it is also preferable to stop somewhere (this is established in \Cref{Cor: Regions}).

Throughout our analysis of the stopping problem, \Cref{Ass:Feller,Ass: Payoff,Ass: Nontrivial} will be in force and no further reference to them will be made. Also $h$ will always denote the function from \Cref{Ass: Payoff}.

\subsection{Preliminary analysis}

We define the norm $\|\cdot\|_h$ on Borel functions $f: \mathbb{R}^d \to \mathbb{R}$ as
\begin{equation*}
    \| f \|_h = \sup_{x \in \mathbb{R}^d} \frac{|f(x)|}{h(x)}.
\end{equation*}
The space of functions with finite $\|\cdot\|_h$-norm is denoted by $\mathcal{B}_h$. For brevity, we denote the resolvent $(\mathcal{R}f)(x) := \lambda \left(R_{r+\lambda} f\right)(x).$

In the next lemma we collect some useful results on the resolvent operator and the space $\mathcal{B}_h$. 
\begin{lemma} \label{Lemma: ResolventProp}
    The resolvent operator satisfies the following properties.
    \begin{enumerate}[\rm (i)]
      \item For every Borel $f \geq 0$ and $i \geq 1$,
            \begin{equation*}
                (\mathcal{R}^{i} f)(x) = \mathbb{E}_x \big[e^{-r T_i} f(X_{T_i})\big].
            \end{equation*}
            In particular, $\mathcal{R}f(x) = \mathbb{E}_x[e^{-r T_1} f(X_{T_1})]$ and one full Erlang cycle is the operator $\mathcal{R}^{n}$.
      \item $\mathcal{R}$ is linear and monotone, and if $0 \leq f_k \uparrow f$ pointwise then $\mathcal{R}f_k \uparrow \mathcal{R}f$.
      \item Let $c \geq 0$ be a constant and $h$ the function in \Cref{Ass: Payoff}. Then $\mathcal{R}c = \frac{\lambda}{\lambda+r} \, c$ and $\mathcal{R}h = h$. Consequently, $\mathcal{R}$ maps $\mathcal{B}_h$ into itself and $\| \mathcal{R} f \|_h \le \| f \|_h$.
      \item Let $f \in \mathcal{B}_h$ be continuous. Then $\mathcal{R} f \in \mathcal{D}(\mathcal{A})$ and $ (\mathcal{A} - (r+\lambda))\mathcal{R}f = -\lambda f.$
    \end{enumerate}
\end{lemma}

\begin{proof}
    Recall from \eqref{Eq: Semigroup} that $P_t f(x) = \mathbb{E}_x[f(X_t)]$.

    \smallskip
    {\it Proof of part }(i). For $i = 1$, conditioning on $T_1$ gives 
    \[
        \mathbb{E}_x[e^{-r T_1} f(X_{T_1})]  =\int_0^{\infty}\lambda e^{-\lambda t}\mathbb{E}_x[e^{-rt}f(X_t)]dt =\lambda\int_0^\infty e^{-(r+\lambda)t} P_t f(x) \, dt = \mathcal{R} f(x).
    \] 
    The general case follows then by induction: $T_{i+1} - T_1$ is $\Erlang(i,\lambda)$-distributed and independent of $\mathcal{F}_{T_1}$, so the induction hypothesis and the strong Markov property at $T_1$ give $(\mathcal{R}^{i}f)(X_{T_1}) = \mathbb{E}_x\big[e^{-r(T_{i+1}-T_1)} f(X_{T_{i+1}}) \mid \mathcal{F}_{T_1}\big]$. Thus,
    \begin{align*}
        (\mathcal{R}^{i+1}f)(x)  & = \mathbb{E}_x[e^{-rT_1}(\mathcal{R}^{i}f)(X_{T_1})] = \mathbb{E}_x[e^{-rT_1}\mathbb{E}_x\big[e^{-r(T_{i+1}-T_1)} f(X_{T_{i+1}}) \mid \mathcal{F}_{T_1}\big]] \\
        &= \mathbb{E}_x[e^{-rT_{i+1}}f(X_{T_{i+1}})],
    \end{align*}
    which yields the claim.

    \smallskip
    {\it Proof of part }(ii). Immediate from (i) and the corresponding properties of the expectation. The last claim follows by monotone convergence.

    \smallskip
    {\it Proof of part }(iii). Taking $f \equiv c$ in (i) gives $\mathcal{R}c = c \, \mathbb{E}[e^{-rT_1}] = \frac{\lambda}{\lambda+r} \, c$, and \Cref{Ass: Payoff}(i) gives $\mathcal{R} h = h$. For $f \in \mathcal{B}_h$ we then have $|\mathcal{R} f| \leq \mathcal{R}|f| \leq \|f\|_h \, \mathcal{R}h = \|f\|_h \, h$ by (ii).

    \smallskip
    {\it Proof of part }(iv). Let $u := \mathcal{R}f$, which is finite by (iii). The Markov property yields the semigroup property $P_t P_s = P_{t+s}$, which then implies by Fubini's theorem and change of variables $v = t+s$ that $e^{-(r+\lambda)t}P_t u(x) = u(x) - \lambda\int_0^t e^{-(r+\lambda)v}P_v f(x) \, dv$. Hence,
    \begin{equation} \label{Eq: OperatorConv}
        \frac{P_t u(x)-u(x)}{t} = \frac{e^{(r+\lambda)t} - 1}{t} \, u(x) - \lambda e^{(r+\lambda)t} \, \frac{1}{t} \int_0^t e^{-(r+\lambda)v} P_v f(x) \, dv .
    \end{equation}
    Since $X$ has right-continuous paths and $f$ is continuous, we have $f(X_v) \to f(x)$ a.s. when $v \downarrow 0$. To show further that also $P_v f(x) \to f(x)$, we show that $\{f(X_v)\}_{v \in [0,1]}$ is uniformly integrable so that Vitali's theorem applies.
    
    By our assumptions $e^{-rv} h(X_v)$ is a non-negative martingale. In particular, for $v \in [0,1]$, we have $e^{-rv} h(X_v) = \mathbb{E}_x [e^{-r \cdot 1} h(X_1) \mid \mathcal{F}_v],$ and $\mathbb{E}_x[e^{-r \cdot 1}h(X_1)] = h(x) < \infty$. Such a family $\{e^{-rv}h(X_v)\}_{v \in [0,1]}$ is thus uniformly integrable by \cite[Thm. 13.4]{Williams1991}. For $v \in [0,1]$,
    \begin{equation*}
        |f(X_v)| \leq \| f\|_h  h(X_v) = \| f \|_h e^{rv} (e^{-rv}h(X_v)) \leq \| f \|_h e^{r} (e^{-rv}h(X_v)),
    \end{equation*}
    so $\{f(X_v)\}_{v \in [0,1]}$ is uniformly integrable as its members are dominated by a uniformly integrable family of functions. Thus $P_v f(x) \to f(x)$ as $v \downarrow 0$. 
    
    Finally, letting $t \downarrow 0$ in \eqref{Eq: OperatorConv} yields $\mathcal{A}u(x) = (r+\lambda)u(x) - \lambda f(x)$, proving the claim.
\end{proof}

\begin{lemma} \label{Lemma: ResolventContinuity}
    Let $f \in \mathcal{B}_h$ be continuous. Then $\mathcal{R} f$ is continuous.
\end{lemma}
\begin{proof}
    Using \Cref{Ass: Payoff}(i) and multiplying by $e^{rt}$ gives $\mathbb{E}_x \big[ h(X_t) \big] = e^{rt} h(x)$ for every $t \geq 0$. Fix $t \geq 0$, let $x_j \to x$ and recall from \eqref{Eq:FellerEquiv} that $\mathbb{P}_{x_j} \circ X_t^{-1} \to \mathbb{P}_x \circ X_t^{-1}$ weakly. Since $f$ and $h \geq 0$ are continuous, the functions $\|f\|_h \, h \pm f$ are continuous and non-negative, so the Portmanteau theorem gives
    \begin{equation} \label{Eq: PortmanteauStep}
        \liminf_j \mathbb{E}_{x_j} \big[\| f \|_h \, h(X_t) \pm f(X_t) \big] \geq \mathbb{E}_{x}\big[\| f \|_h \, h(X_t) \pm f(X_t)\big].
    \end{equation}
    Since $\mathbb{E}_{x_j}[h(X_t)] = e^{rt} h(x_j) \to e^{rt} h(x) = \mathbb{E}_{x}[h(X_t)] < \infty$ by continuity of $h$, the term $\|f\|_h\,\mathbb E_{x_j}[h(X_t)]$ converges to a finite limit and can be subtracted from both sides. Then the two inequalities from \eqref{Eq: PortmanteauStep} (one with $+$ and one with $-$) combine to $\mathbb{E}_{x_j} \big[ f(X_t) \big] \to \mathbb{E}_x\big[ f(X_t) \big]$. Finally 
    \begin{equation*}
        e^{-(r+\lambda)t} |\mathbb{E}_{x_j} \big[ f(X_t) \big]| \leq \| f \|_h \, e^{-\lambda t} h(x_j) \leq \|f\|_h \, e^{-\lambda t} \sup_j h(x_j) < \infty,
    \end{equation*}
    so the dominated convergence theorem applied to  \eqref{Eq:ResolventDefinition} yields $(\mathcal{R}f)(x_j) \to (\mathcal{R}f)(x)$, completing the proof.
\end{proof}

\section{Finite-horizon stopping problems} \label{Section: FiniteHorizon}

The infinite-horizon problem \eqref{Eq: Vm} will be approached through a family of finite-horizon problems in which only finitely many stopping opportunities are offered. To guarantee a non-negative payoff, we assume that if the agent decides not to exercise at any of these opportunities, she receives zero payoff. 

For $m \in \{0,1,\dots,n\}$ and $k \in \mathbb{N}_0$ define
\begin{equation} \label{Eq: Tmk}
    \mathcal{T}_{m,k} := \Big\{ \tau \in \mathcal{T} : \tau(\omega) \in \big\{ T_{m+in}(\omega) : i \in \{0,1,\dots,k\} \big\} \cup \{\infty\} \text{ for every } \omega \in \Omega \Big\}.
\end{equation}
Then the value function of the finite-horizon problem in phase $m$ with horizon $k$ is defined as
\begin{equation} \label{Eq: Vmk}
    V_{m,k}(x) := \sup_{\tau \in \mathcal{T}_{m,k}} \mathbb{E}_x \left[ e^{-r\tau} g(X_\tau) \right], \quad x \in \mathbb{R}^d .
\end{equation}
An agent in phase $m$ with horizon $k$ thus faces the $k+1$ opportunities $T_m < T_{m+n} < \cdots < T_{m+kn}.$ At the first $k$ of these she may either exercise or wait, while at the last one she either exercises and collects $g\big(X_{T_{m+kn}}\big)$ or never stops and receives $0$. Clearly
\begin{equation} \label{Eq: Nesting}
    \mathcal{T}_{m,k} \subseteq \mathcal{T}_{m,k+1} \subseteq \mathcal{T}_m , \quad k \in \mathbb{N}_0,
\end{equation}
where both inclusions are immediate from \eqref{Eq: Tm} and \eqref{Eq: Tmk}.

For $k = 0$, the only decision left is to exercise and get $g$ or wait and get $0$. Thus, it is never optimal to exercise when $g$ is negative. This allows us to assume similar to \Cref{Remark: NonnegPayoff} that $g \geq 0$ also in the finite-horizon case. Since $T_0 = 0$, every $\tau \in \mathcal{T}_{m, 0}$ takes values in $\{T_m, \infty\}$, and since $g \geq 0$ the supremum in \eqref{Eq: Vmk} is attained by $\tau = T_m$. \Cref{Lemma: ResolventProp}(i) therefore gives the final values
\begin{align}    
    V_{m,0}(x) &= \mathbb{E}_x\big[ e^{-rT_m} g(X_{T_m}) \big] = (\mathcal{R}^{m} g)(x),
    \quad m \in \{1,\dots,n\}, \label{Eq: Vm0} \\
    V_{0,0}(x) &= g(x), \label{Eq: V00} 
\end{align}
where $T_m \sim \Erlang(m,\lambda)$ is the $m$-th jump time of $N$.

The next lemma formalizes the idea that having a longer time horizon cannot decrease value.

\begin{lemma} \label{Lemma: HorizonMonotone}
    For every $m \in \{0,1,\dots,n\}$ the sequence $(V_{m,k})_{k \in \mathbb{N}_0}$ is
    non-decreasing: $V_{m,k}(x) \leq V_{m,k'}(x)$ for every $k \leq k'$ and $x \in \mathbb{R}^d$. Moreover $V_{m,k} \leq V_m$ for every $k$.
\end{lemma}

\begin{proof}
    Since taking the supremum over a larger class of stopping times can only increase the value, the claim follows by \eqref{Eq: Nesting}.
\end{proof}

To characterize the value of the problem \eqref{Eq: Vmk}, consider an agent who is a full Erlang cycle away from the next stopping opportunity and has $k+1$ opportunities left. She first waits for the next opportunity, which by \Cref{Lemma: ResolventProp}(i) corresponds to the operator $\mathcal{R}^n$. At that opportunity, she compares the value of stopping $g$ with the value of postponing her stopping decision to the next opportunity, which is the value of the same problem with $k$ opportunities. This suggests that the sequence of candidate value functions $G_k$ should satisfy the Bellman principle
\begin{equation} \label{Eq: Gk}
    G_{-1} := 0, \quad G_k := \mathcal{R}^{n}\big( g \vee G_{k-1} \big),
    \quad k \in \mathbb{N}_0,
\end{equation}
where the initial value $G_{-1} = 0$ describes the convention in \eqref{Eq: Convention}. Consequently, at her last opportunity she compares $g$ with $G_{-1}=0$ and always takes $g \vee G_{-1} = g$. In particular $G_0 = \mathcal R^n g = V_{n,0}$ by \eqref{Eq: Vm0}. 

\begin{lemma} \label{Lemma: ContinuationSets}
    Let $A_{-1} := \varnothing$,
    \begin{equation} \label{Eq: Ak}
        A_k := \big\{ x \in \mathbb{R}^d : g(x) < G_k(x) \big\}, \quad k \in \mathbb{N}_0,
    \end{equation}
    and $G_k$ be as in \eqref{Eq: Gk}. Then, for every $k \in \mathbb{N}_0$,
    \begin{enumerate}[\rm (i)]
        \item $G_k$ is continuous and $G_k \in \mathcal{B}_h$ with $\|G_k\|_h \leq \|g\|_h$;
        \item $G_{k-1} \leq G_k$, and hence $A_{k-1} \subseteq A_k$;
        \item $A_k$ is open and non-empty; 
        \item $G_k \leq \sum_{i=1}^{\infty}\mathcal{R}^ig = \lambda (R_rg) < \infty$;
        \item $\bigcup_{k \geq 0} A_k \neq \mathbb{R}^d$.
    \end{enumerate}
\end{lemma}
\begin{proof}
    (i) By \Cref{Ass: Payoff} and \Cref{Remark: NonnegPayoff} the payoff function is continuous and $g \in \mathcal{B}_h$. We argue by induction. Since \Cref{Lemma: ResolventProp}(iii) keeps each application of resolvent to $g$ in $\mathcal{B}_h$ without increasing its norm, we can apply \Cref{Lemma: ResolventContinuity} $n$ times to deduce that $G_0 = \mathcal{R}^{n}g$ is also continuous, $G_0 \in \mathcal{B}_h$, and $\|G_0\|_h \leq \|g\|_h$. Suppose the claim holds for $G_{k-1}$. Since the maximum of two continuous functions is continuous and
    \begin{equation*}
        \| g \vee G_{k-1} \|_h
        = \sup_{x} \frac{g(x) \vee G_{k-1}(x)}{h(x)}
        = \|g\|_h \vee \|G_{k-1}\|_h = \|g\|_h
    \end{equation*}
    by induction hypothesis, we find that $g \vee G_{k-1}$ is a continuous element of $\mathcal{B}_h$. As above, taking the resolvent $n$ times retains these properties, and thus $G_k = \mathcal{R}^{n}(g \vee G_{k-1})$ is continuous, $G_k \in \mathcal{B}_h$ and $\|G_k\|_h \leq \|g\|_h$.

    (ii) For $k = 0$ this is $G_{-1} = 0 \leq G_0$. Assume that $G_{k-1} \geq G_{k-2}$. Then $g \vee G_{k-1} \geq g \vee G_{k-2}$ and since $\mathcal{R}$ is monotonic by \Cref{Lemma: ResolventProp}(ii), we get $G_k \geq G_{k-1}$. Thus, the claim holds by induction. The property that $A_{k-1} \subseteq A_k$ is then immediate from the definition in \eqref{Eq: Ak}.

    (iii) Since $g$ is continuous and $G_k$ is continuous by (i), the function $d_k := g - G_k$ is also continuous. The set $A_k = d_k^{-1} \big((-\infty,0) \big)$ is therefore open as the preimage of an open set. 
    
    To show that each $A_k$ is non-empty, we note that by \Cref{Lemma: ResolventProp}(i) we get $\mathbb{E}_{x}\big[e^{-rT_n}g(X_{T_n})\big] = (\mathcal{R}^{n}g)(x) = G_0(x)$. Hence, the state $\hat{x}$ in \Cref{Ass: Nontrivial} satisfies $g(\hat{x}) < G_0(\hat{x})$, which implies that $\hat{x} \in A_0 \subseteq A_k$ by (ii). 
    

    (iv) Since $g \vee G_{k-1} \leq g + G_{k-1}$, the recursion \eqref{Eq: Gk} gives (by induction) that $G_k \leq \sum_{j=1}^{k+1} (\mathcal{R}^n)^j g.$ By \Cref{Lemma: ResolventProp}(i), we have $(\mathcal{R}^i g)(x) = \mathbb{E}_x[e^{-rT_i}g(X_{T_i})]$, where $T_i \sim \Erlang(i, \lambda)$. Thus,
    \begin{align*}
        \mathbb{E}_x[e^{-rT_i} g(X_{T_i})] & = \int_0^{\infty}e^{-rt} (P_tg)(x) \, p_{T_i}(t) \,dt 
        = \int_0^\infty e^{-rt}(P_tg)(x) \frac{\lambda^i t^{i-1}}{(i-1)!} e^{-\lambda t} \, dt.
    \end{align*}
    Since $g \geq 0$, we can change the order of the sum and the integral, yielding
    \begin{equation} \label{Eq: RinftyBound}
    \begin{aligned}
        \sum_{i=1}^\infty (\mathcal{R}^i g)(x)
        = \int_0^\infty e^{-rt}(P_tg)(x) \lambda e^{-\lambda t} \sum_{i=1}^\infty \frac{(\lambda t)^{i-1}}{(i-1)!} \, dt 
        & = \lambda \int_0^\infty e^{-rt}(P_tg)(x) \, dt \\
        & = \lambda (R_rg)(x) < \infty,
    \end{aligned}
    \end{equation}
    where the finiteness follows by \Cref{Ass: Payoff}. By (ii) $(G_k)$ is non-decreasing, and \eqref{Eq: RinftyBound} gives
    \[
        0 \leq G_k(x) \leq \sum_{j=1}^{k+1}((\mathcal{R}^n)^j g)(x) \leq \sum_{j=1}^\infty((\mathcal{R}^n)^j g)(x)\leq \sum_{i=1}^\infty(\mathcal{R}^i g)(x)= \lambda(R_rg)(x) < \infty
    \]
    for every $k$.
    
    (v) Since $(G_k)$ is monotone and dominated by $\lambda (R_rg)$ by item (iv), the limit $\lim_{k \to \infty} G_k =: G_\infty$ must exist and be finite. The monotone convergence theorem then gives
    \begin{align*}
        G_\infty(x) & = \lim_{k\to\infty}\mathbb{E}_x \left[ e^{-rT_n} (g\vee G_{k-1})(X_{T_n}) \right] 
        = \mathbb{E}_x \left[ e^{-rT_n} (g\vee G_\infty)(X_{T_n}) \right] = \mathcal{R}^n(g \vee G_\infty)(x).
    \end{align*}
    
    Finally, suppose (aiming for contradiction) that $\bigcup_{k \geq 0} A_k = \mathbb{R}^d$. Then $g < G_\infty$ everywhere, so $G_\infty = \mathcal{R}^n G_\infty$. Consequently, for every $l \geq 1$,
    \[
        0 \leq G_\infty = \mathcal{R}^{nl} G_\infty \leq \mathcal{R}^{nl} \sum_{j\geq1} (\mathcal{R}^n)^j g = \sum_{j \geq l+1} (\mathcal{R}^n)^j g \longrightarrow 0
    \]
    as $l \to \infty$. Hence $G_\infty = 0$, contradicting $g < G_\infty$. The claim follows.
\end{proof}

Part (ii) of \Cref{Lemma: ContinuationSets} says that extra opportunities cannot hurt: the more stopping opportunities remain, the larger the set of states at which it is worth passing up the present one.

Fix $m \in \{0, 1, \dots, n\}$ and $k \in \mathbb{N}_0$, and define for $i \in \{0, 1, \dots, k\}$ that $S_i := T_{m+in}$, which are the stopping opportunities available to the agent in phase $m$ with horizon $k$. At $S_i$ she has $k-i$ further chances to stop, so continuing leaves her with a phase-$n$ problem with horizon $k-i-1$. The natural rule is therefore to continue exactly when $X_{S_i}$ lies in $A_{k-1-i}$. Consequently, we define
\begin{equation} \label{Eq: StoppingRule}
    \iota_{m,k} := \inf\big\{ i \in \{0,1,\dots,k\} : X_{S_i} \notin A_{k-1-i} \big\}, \quad 
    \tau_{m,k} := S_{\iota_{m,k}} = T_{m + n\,\iota_{m,k}} .
\end{equation}
Since $A_{-1} = \varnothing$ implies $\iota_{m,k} \le k$, the index set in \eqref{Eq: StoppingRule} is non-empty. Hence, $\tau_{m,k}$ is well-defined, finite and satisfies $\tau_{m, k} \leq T_{m+kn}$ surely.

We can now establish the optimal stopping strategy and the value function in the finite horizon problem.
\begin{theorem} \label{Theorem: FiniteHorizon}
    Let $m \in \{0,1,\dots,n\}$ and $k \in \mathbb{N}_0$. Then
    $\tau_{m,k} \in \mathcal{T}_{m,k}$ and
    \begin{equation} \label{Eq: VmkFormula}
        V_{m,k}(x) = \mathbb{E}_x\Big[ e^{-r\tau_{m,k}} g\big(X_{\tau_{m,k}}\big) \Big]
        = \mathcal{R}^{m}\big( g \vee G_{k-1} \big)(x), \quad x \in \mathbb{R}^d ,
    \end{equation}
    so that $\tau_{m,k}$ is optimal for \eqref{Eq: Vmk}. In particular $V_{n,k} = G_k$.
\end{theorem}

\begin{proof}
    Denote $\mathcal{F}_{T_i} := \{A \in \mathcal{F} \mid \forall s \geq 0: A \cap \{T_i \leq s\} \in \mathcal{F}_s\}$ and let $\mathbb{F}_S := (\mathcal{F}_{S_i} \, ; \, i \geq 0) = (\mathcal{F}_{T_{m+in}} \, ; \, i \geq 0)$. Since $\{T_i \le t\} = \{N_t \ge i\} \in \mathcal{F}_t$, each $T_i$ is an $\mathbb{F}$-stopping time, and because $S_i \le S_{i+1}$, we have $\mathcal{F}_{S_i} \subseteq \mathcal{F}_{S_{i+1}}$, so $\mathbb{F}_S$ is a filtration.

    For $i \in \{0,1,\dots,k\}$ define $Y_i = e^{-rS_i}(g \vee G_{k-1-i})(X_{S_i}).$ Since $0 \leq Y_i \leq \|g\|_h \, e^{-rS_i} h(X_{S_i})$ by \Cref{Lemma: ContinuationSets}(i) and $\mathbb{E}_x[e^{-rS_i}h(X_{S_i})] \leq h(x)$ by \eqref{Eq: hSupermartingale}, each $Y_i$ is integrable. Furthermore, for $i \in \{0, \ldots, k-1\}$
    \begin{align*}
        Y_i &= e^{-rS_i}(g \vee G_{k-1-i})(X_{S_i}) \geq e^{-rS_i}G_{k-1-i}(X_{S_i}) \\
        &=e^{-rS_i}\mathcal{R}^n(g \vee G_{k-2-i})(X_{S_i})=e^{-rS_i}\mathbb{E}_{X_{S_i}}[e^{-r T_n}(g \vee G_{k-2-i})(X_{T_n})] \\
        &= \mathbb{E}_x[e^{-rS_{i+1}}(g\vee G_{k-1-(i+1)})(X_{S_{i+1}})|\mathcal{F}_{S_i}] = \mathbb{E}_x[Y_{i+1} \mid \mathcal{F}_{S_i}]
    \end{align*}
    where the first equality in the last line follows from the strong Markov property. Hence, $(Y_i)_{i=0}^k$ is a supermartingale with respect to the filtration $\mathbb{F}_S$. For $\tau \in \mathcal{T}_{m,k}$ let $\iota_\tau$ denote its index, i.e. $\iota_\tau := i$ on $\{\tau = S_i\}$ and $\iota_\tau := \infty$ on $\{\tau = \infty\}$. Since $\{\tau = S_i\} \in \mathcal{F}_{S_i} \subseteq \mathcal{F}_{S_j}$ for $i \leq j$, we have $\{\iota_\tau \leq j\} = \bigcup_{i \leq j} \{\tau = S_i\} \in \mathcal{F}_{S_j}$, so $\iota_\tau$ is an $\mathbb{F}_S$-stopping time. Conversely, $\{\iota_{m,k} = i\} \in \mathcal{F}_{S_i}$ by \eqref{Eq: StoppingRule}, so 
    $$
        \{\tau_{m,k} \leq  t\} = \bigcup_{i = 0}^k \big(\{\iota_{m,k} = i\} \cap \{S_i \leq t\}\big) \in \mathcal{F}_t,
    $$
    and hence $\tau_{m,k} \in \mathcal{T}_{m,k}$.
    
    Thus, the optional stopping theorem applied at the bounded $\mathbb F_S$-stopping time $\iota_\tau \wedge k$ implies
    \begin{equation} \label{Eq: OptStopFH}
    \begin{aligned}
        \mathbb{E}_x[Y_0] \geq \mathbb{E}_x[Y_{\iota_\tau \wedge k}] & = \mathbb{E}_x \big[e^{-rS_{\iota_\tau \wedge k}}(g \vee G_{k-1-(\iota_\tau \wedge k)})(X_{S_{\iota_\tau \wedge k}})\big] \\
        & \geq \mathbb{E}_x\big[e^{-rS_{\iota_\tau}}g(X_{S_{\iota_\tau}})\mathbbm{1}_{\{\iota_\tau \leq k\}}\big] = \mathbb{E}_x[e^{-r\tau}g(X_\tau)],
    \end{aligned}
    \end{equation}
    where the last inequality follows from $g \vee G_{k-1-\iota_{\tau}} \geq g$ on $\{\iota_\tau \leq k\}$ and the non-negativity of the integrand on $\{\iota_\tau = \infty \}$. Since $\mathbb{E}_x[Y_0] = \mathbb{E}_x[e^{-rS_0}(g \vee G_{k-1})(X_{S_0})] = \mathcal{R}^m(g \vee G_{k-1})(x)$ by \Cref{Lemma: ResolventProp}(i), we find by \eqref{Eq: OptStopFH} that
    \begin{equation} \label{Eq: FHvalueDom}
        \mathcal{R}^m(g \vee G_{k-1})(x) \geq V_{m,k}(x).
    \end{equation}
    
    Finally, we show that $\tau_{m,k} = S_{\iota_{m,k}} = T_{m+n\iota_{m,k}}$ attains the value $\mathcal{R}^m(g \vee G_{k-1})(x)$ by studying the stopped process
    \begin{align*}
        Q_i := Y_{i \wedge \iota_{m,k}} = e^{-rS_{i \wedge \iota_{m,k}}} \big(g \vee G_{k-1-(i \wedge \iota_{m,k})}\big)\big(X_{S_{i \wedge \iota_{m,k}}}\big), \quad i \in \{0,1,\dots,k\}.
    \end{align*}
    We first find that
    \begin{align} \label{Eq: MartProofStart}
        \mathbb{E}_x[Q_i \mid \mathcal{F}_{S_{i-1}}] = \mathbbm{1}(\iota_{m,k} \geq i) \, \mathbb{E}_x[Y_i \mid \mathcal{F}_{S_{i-1}}] + \sum_{j=0}^{i-1}Y_j \mathbbm{1}(\iota_{m,k} =j).
    \end{align}
    Then the first term in \eqref{Eq: MartProofStart} can be seen to be
    \begin{align*}
        & \mathbb{E}_x[Y_i \mid \mathcal{F}_{S_{i-1}}] \, \mathbbm{1}(\iota_{m,k} \geq i)  = \mathbb{E}_x [e^{-r S_i}(g \vee G_{k-1-i})(X_{S_i}) \mid \mathcal{F}_{S_{i-1}}] \mathbbm{1}(\iota_{m,k} \geq i) \\
        &= e^{-rS_{i-1}} \mathbb{E}_{X_{S_{i-1}}}[e^{-rT_n}(g \vee G_{k-1-i})(X_{T_n})] \, \mathbbm{1}(\iota_{m,k} \geq i) \\
        & = e^{-rS_{i-1}}\mathcal{R}^n (g \vee G_{k-1-i})(X_{S_{i-1}}) \, \mathbbm{1}(\iota_{m,k} \geq i) \\
        &= e^{-rS_{i-1}} G_{k-i} (X_{S_{i-1}}) \, \mathbbm{1}(\iota_{m,k} \geq i) = e^{-rS_{i-1}} (g \vee G_{k-i})(X_{S_{i-1}}) \, \mathbbm{1}(\iota_{m,k} \geq i) = Y_{i-1} \, \mathbbm{1}(\iota_{m,k} \geq i),
    \end{align*}
    where we have used the strong Markov property, the identity $G_{k-i} = \mathcal{R}^n (g \vee G_{k-1-i})$, and that on $\{\iota_{m,k} \geq i\}$ we have $g(X_{S_{i-1}}) < G_{k-i}(X_{S_{i-1}})$. Hence,
    \begin{align*}
        \mathbb{E}_x[Q_i \mid \mathcal{F}_{S_{i-1}}] 
        &= Q_{i-1} \, \mathbbm{1}(\iota_{m,k} \geq i) + \sum_{j=0}^{i-1}Q_{i-1}\, \mathbbm{1}(\iota_{m,k} = j) = Q_{i-1},
    \end{align*}
    which shows that the stopped process $Q_i$ is a martingale with respect to the filtration $\mathbb{F}_S$. Since $\iota_{m,k} \leq k$, it finally follows that
    \begin{align*}
        \mathcal{R}^m(g \vee G_{k-1})(x) &= \mathbb{E}_x[Q_0] = \mathbb{E}_x[Q_k]  = \mathbb{E}_x[Y_{\iota_{m,k}}] \\
        &= \mathbb{E}_x[e^{-rS_{\iota_{m,k}}}(g \vee G_{k-1-\iota_{m,k}})(X_{S_{\iota_{m,k}}})] = \mathbb{E}_x[e^{-r\tau_{m,k}}g(X_{\tau_{m,k}})],
    \end{align*}
    where the last equality follows because $X_{S_{\iota_{m,k}}} \notin A_{k-1-\iota_{m,k}}$. Thus, the value $\mathcal{R}^m(g \vee G_{k-1})(x)$ is attained by the stopping time $\tau_{m,k}$. Together with \eqref{Eq: FHvalueDom} this proves \eqref{Eq: VmkFormula} and the optimality of $\tau_{m,k}$. Lastly, \eqref{Eq: Gk} gives for $m=n$ that $V_{n,k} = \mathcal{R}^n(g \vee G_{k-1}) = G_k$, completing the proof.
\end{proof}

\begin{corollary} \label{Cor: Recursion}
    For every $k \in \mathbb{N}_0$,
    \begin{align}
        V_{m,k} &= \mathcal{R}\,V_{m-1,k}, \quad m \in \{1,\dots,n\}, \label{Eq: RecursionPhase} \\
        V_{0,k} &= g \vee V_{n,k-1},  \quad k \geq 1, \quad V_{0,0} = g . \label{Eq: RecursionHorizon}
    \end{align}
\end{corollary}
\begin{proof}
    By \Cref{Theorem: FiniteHorizon} $V_{m,k} = \mathcal{R}^{m}\big(g \vee G_{k-1}\big)$ for every $m \in \{0,1,\dots,n\}$. Hence, for $m \geq 1$,
    \begin{equation*}
        \mathcal{R} V_{m-1,k} = \mathcal{R} \mathcal{R}^{m-1}\big(g \vee G_{k-1}\big)
        = \mathcal{R}^{m}\big(g \vee G_{k-1}\big) = V_{m,k}.
    \end{equation*}
    Moreover, by \Cref{Theorem: FiniteHorizon}
    \begin{align*}
        V_{0,k}(x) = \mathcal{R}^0(g \vee G_{k-1})(x) = (g \vee G_{k-1})(x) = (g \vee V_{n,k-1})(x) = g(x) \vee V_{n,k-1}(x)
    \end{align*}
    proving the second claim. 
\end{proof}

At each opportunity, the agent chooses between stopping and continuing with one fewer opportunity. The finite-horizon values can thus be computed recursively by applying the resolvent operator $\mathcal{R}$ one phase at a time.

\section{The infinite-horizon problem} \label{Section: InfiniteHorizon}

We now return to the problem \eqref{Eq: Vm}. The first lemma shows that the finite-horizon problems of \Cref{Section: FiniteHorizon} approximate the value in \eqref{Eq: Vm} from below and that the approximation is exact in the limit. Intuitively, an agent that has infinitely many opportunities can be approximated by an agent that has a sufficiently long but finite horizon.
\begin{lemma} \label{Lemma: HorizonConvergence}
    For every $m \in \{0,1,\dots,n\}$ and every $x \in \mathbb{R}^d$,
    \begin{equation*}
        V_{m,k}(x) \uparrow V_m(x) \quad \text{as } k \to \infty .
    \end{equation*}
\end{lemma}
\begin{proof}
    By \Cref{Lemma: HorizonMonotone}, $(V_{m,k}(x))_k$ is non-decreasing and bounded above by $V_m(x)$. So the limit exists and $ \lim_{k \to \infty}V_{m,k}(x) \leq V_m(x)$. Conversely, let $\tau \in \mathcal{T}_m$ and consider the stopping time $\tau \wedge T_{m+kn} \in \mathcal T_{m,k}$. Since $g \geq 0$ and $\tau \wedge T_{m+kn} = \tau$ on $\{\tau \leq T_{m+kn}\}$,
    \begin{equation*}
        V_{m,k}(x)\ \ge\ \mathbb E_x\big[e^{-r(\tau \wedge T_{m+kn})} g(X_{\tau \wedge T_{m+kn}})\big]
        \ \ge\ \mathbb E_x\big[e^{-r\tau}g(X_\tau)\mathbbm 1_{\{\tau\le T_{m+kn}\}}\big].
    \end{equation*}
    As $T_{m+kn} \uparrow \infty$, monotone convergence and 
    \eqref{Eq: Convention} give $\lim_{k\to\infty} V_{m,k}(x)\ge\mathbb E_x[e^{-r\tau}g(X_\tau)]$. Taking the supremum over $\tau\in\mathcal T_m$ yields $\lim_{k\to\infty} V_{m,k}(x)\ge V_m(x)$.
\end{proof}

Recall that by \Cref{Lemma: ContinuationSets}(ii) and (iv), the limit $G_\infty(x) = \lim_{k \to \infty}G_k(x)$ exists and is finite. The following theorem establishes that the value $V_m$ can be represented using $G_{\infty}$.

\begin{theorem} \label{Theorem: InfiniteIdentification}
    For every $m \in \{0, 1, \dots, n\}$,
    \begin{equation} \label{Eq: VmFormula}
        V_m = \mathcal{R}^{m} \big( g \vee G_\infty \big) .
    \end{equation}
    In particular $V_n = G_\infty$ and $V_0 = g \vee V_n$, so that
    \begin{equation} \label{Eq: InfiniteRecursion}
        V_{m+1} = \mathcal{R}V_m, \quad  m \in \{0, 1, \ldots, n-1\}, \quad V_0 = g \vee \mathcal{R}^{n} V_0 .
    \end{equation}
    Each $V_m$ is lower semicontinuous, $V_m \in \mathcal{B}_h$, and $\|V_m\|_h \leq \|g\|_h$.
\end{theorem}
\begin{proof}
    Since $V_{n,k} = G_k$ for every $k$ by \Cref{Theorem: FiniteHorizon}, it follows from
    \Cref{Lemma: HorizonConvergence} that $V_n = G_{\infty}$. Furthermore, by
    \Cref{Cor: Recursion} and \Cref{Lemma: HorizonConvergence},
    \begin{equation*}
        V_0 = \lim_{k\to\infty} V_{0,k} = \lim_{k\to\infty} \big(g \vee V_{n,k-1}\big) = g \vee V_n
        = g \vee G_\infty.
    \end{equation*}
    Let $m \in \{1, \dots, n\}$. By \Cref{Theorem: FiniteHorizon}, $V_{m,k} = \mathcal{R}^m(g\vee G_{k-1}) = \mathcal{R}^m V_{0,k}$, so \Cref{Lemma: HorizonConvergence} and \Cref{Lemma: ResolventProp}(i) give
    \begin{align*}
        V_m(x) = \lim_{k \to \infty}V_{m,k}(x) = \lim_{k \to \infty}\mathbb{E}_x\big[e^{-rT_m}V_{0,k}(X_{T_m})\big].
    \end{align*}
    Because $V_{0,k} \uparrow V_0$, monotone convergence gives
    \begin{align*}
        \lim_{k \to \infty} \mathbb{E}_x \big[e^{-rT_m} V_{0,k}(X_{T_m})\big]
        = \mathbb{E}_x \big[e^{-rT_m} V_{0}(X_{T_m})\big] = \mathcal{R}^m V_{0}(x)
        = \mathcal{R}^m (g \vee G_{\infty})(x),
    \end{align*}
    which establishes \eqref{Eq: VmFormula}.
    
    Equation \eqref{Eq: VmFormula} gives $V_{m+1} = \mathcal{R}\, \mathcal{R}^m(g\vee G_\infty) = \mathcal{R}V_m$, and also $V_0 = g \vee V_n = g \vee \mathcal{R}^n V_0$, yielding \eqref{Eq: InfiniteRecursion}.

    Since $V_{m,k}$ are continuous by \Cref{Lemma: ResolventContinuity} and \Cref{Lemma: ContinuationSets}(i), and $V_m$ is the monotonic limit of $V_{m,k}$ by \Cref{Lemma: HorizonConvergence}, each $V_m$ is lower semicontinuous. Finally, as $G_k \leq \|g\|_h \, h$ for all $k$, we also have $G_\infty \leq \|g\|_h \, h$. Thus, $\|g \vee G_\infty\|_h \le \|g\|_h$ and the last claim then follows by \Cref{Lemma: ResolventProp}(iii).
\end{proof}

By \Cref{Theorem: InfiniteIdentification}, the agent compares the payoff $g$ with the value of waiting until the next opportunity $V_n$. This leads to the usual decomposition of the state space into two regions.

\begin{corollary} \label{Cor: Regions}
    Define the \emph{continuation region} and the \emph{stopping region} as
    \begin{equation} \label{Eq: Regions}
        \mathcal{C} := \big\{ x \in \mathbb{R}^d : g(x) < V_n(x) \big\}, \quad
        \mathcal{S} := \mathbb{R}^d \setminus \mathcal{C} = \big\{ x : g(x) \geq V_n(x) \big\}.
    \end{equation}
    Then $\mathcal{C} = \bigcup_{k \geq 0} A_k$ is open and non-empty, $\mathcal{S}$ is closed and non-empty, and $V_0 = g$ on $\mathcal{S}$, $V_0 = V_n$ on $\mathcal{C}$.
\end{corollary}
\begin{proof}
    By \Cref{Theorem: FiniteHorizon}, we can write 
    \begin{equation*} 
        A_k = \big\{ x \in \mathbb{R}^d : g(x) < V_{n, k}(x) \big\}, \quad k \in \mathbb{N}_0.
    \end{equation*}
    Fix $x \in \mathbb{R}^d$. If $x \in \bigcup_{k \geq 0} A_k$, then $x \in A_k$ for some $k$, which implies $g(x) < V_{n,k}(x) \leq V_n(x),$ and thus $x \in \mathcal{C}$.

    Conversely, if $x \notin \bigcup_{k \geq 0} A_k$, we see that $g(x) \geq V_{n,k}(x)$ for all $k$, and hence by \Cref{Lemma: HorizonConvergence} $g(x) \geq \lim_{k \to \infty} V_{n,k}(x) = V_n(x).$ Thus $x \in \mathcal{S}$, yielding $\mathcal{C} = \bigcup_{k \geq 0} A_k$. By \Cref{Lemma: ContinuationSets}(iii) the set $\mathcal{C}$ is open since it is a union of open sets, and non-empty since $A_0$ is non-empty. Hence, $\mathcal{S}$ is closed as the complement of $\mathcal{C}$, and it is non-empty due to \Cref{Lemma: ContinuationSets}(v).

    Lastly, by \Cref{Theorem: InfiniteIdentification} $V_0 = g \vee V_n$. On $\mathcal{S}$ we have $g \geq V_n$, so $V_0 = g$. On $\mathcal{C}$ we have $g < V_n$, so $V_0 = V_n$.
\end{proof}

As the name for the set $\mathcal{S}$ suggests, a natural candidate for an optimal stopping rule is to stop at the first opportunity at which the state lies in the stopping region $\mathcal{S}$. To show that this rule is optimal, we need the following  result.

\begin{lemma} \label{Lemma: UniformIntegrability}
    \begin{enumerate}[\rm (i)]
        \item $V_0 \le \sum_{i \ge 0} \mathcal{R}^i g$. In particular, $\mathcal{R}^l V_0 \to 0$
        as $l \to \infty$;
        \item For every $m$ and $x$, the family $\{ e^{-r\tau} V_0(X_\tau) : \tau \in \mathcal{T}_m \}$ is $\mathbb{P}_x$-uniformly integrable.
    \end{enumerate}
\end{lemma}
\begin{proof}
    Denote $\Xi := \sum_{i \geq 0}e^{-rT_i}g(X_{T_i})$. By \Cref{Lemma: ContinuationSets}(iv), $\sum_{i \geq 1} \mathcal{R}^ig = \lambda R_rg < \infty$, so \Cref{Lemma: ResolventProp}(i) and monotone convergence give $\mathbb{E}_x \Xi = g(x)+\lambda R_rg(x) < \infty.$ \Cref{Lemma: ContinuationSets}(iv) also yields
    \begin{align*}
        V_ n= G_\infty = \lim_{k \to \infty}G_k \leq \sum_{i \geq 1}\mathcal{R}^i g, 
    \end{align*}
    which in turn implies 
    \begin{equation} \label{Eq: V0Bound}
        V_0 = g \vee V_n \leq \sum_{i \geq 0}\mathcal{R}^i g.
    \end{equation}
    Then applying $\mathcal{R}^l$ we get by \Cref{Lemma: ResolventProp}(ii) that $\mathcal{R}^l V_0 \leq \sum_{i \geq l} \mathcal{R}^i g.$ As $\sum_{i \geq l} \mathcal{R}^i g$ is a tail of an absolutely convergent series, it must approach $0$, proving (i). Let $\tau \in \mathcal{T}_m$ and consider the event $\{ \tau = T_{m+ni} \}$. On this event, the strong Markov property at $T_{m+ni}$ and \Cref{Lemma: ResolventProp}(i) yield 
    \begin{align*}
        \mathbb{E}_x \Big[\sum_{l > m+ni} e^{-rT_l} g(X_{T_l}) \mid \mathcal{F}_{T_{m+ni}} \Big] = e^{-r T_{m+ni}} \sum_{j \geq 1} \mathcal{R}^j g(X_{T_{m+ni}}).
    \end{align*}
    Hence, again on $\{ \tau = T_{m+ni} \}$, we get by \eqref{Eq: V0Bound},
    \begin{equation*}
        e^{-r\tau} V_0(X_\tau) \leq e^{-r T_{m+ni}} g(X_{T_{m+ni}}) + \mathbb{E}_x \Big[ \sum_{l> m+ni} e^{-rT_l} g(X_{T_l}) \mid \mathcal{F}_{T_{m+ni}} \Big] \leq \Xi+\mathbb{E}_x[ \Xi \mid \mathcal{F}_\tau].
    \end{equation*}
    Thus $0 \leq e^{-r\tau} V_0(X_\tau) \leq \Xi + \mathbb{E}_x[\Xi \mid \mathcal{F}_\tau]$ for every $\tau \in \mathcal{T}_m$. As $\Xi$ is integrable, the family $\{\mathbb{E}_x[\Xi \mid \mathcal G]: \mathcal G \subseteq \mathcal F\}$ is uniformly integrable by \cite[Thm. 13.4]{Williams1991}. Hence the family $\{ e^{-r\tau}V_0(X_\tau): \tau \in \mathcal{T}_m \}$ is dominated by a uniformly integrable family, and hence uniformly integrable itself. This proves (ii).
\end{proof}

\begin{theorem} \label{Theorem: OptimalRule}
    Let $m \in \{0,1,\dots, n\}$, $S_i := T_{m+in}$, and
    \begin{equation*}
        \iota^*_m := \inf\{i\in\mathbb{N}_0: X_{S_i}\in \mathcal{S} \}, \quad
        \tau^*_m := S_{\iota^*_m},
    \end{equation*}
    where we take $\inf \emptyset := \infty$ and $S_{\infty} := \infty.$ Then $\tau^*_m \in \mathcal{T}_m$ and $V_m(x) = \mathbb{E}_x \big[e^{-r \tau^*_m} g(X_{\tau^*_m}) \big]$ for every $x$.
\end{theorem}

\begin{proof}
    As in the proof of \Cref{Theorem: FiniteHorizon}, $\iota^*_m$ is a stopping time with respect to $\mathbb{F}_S = (\mathcal{F}_{S_i})_{i \geq 0}$, and $\tau^*_m \in \mathcal{T}_m$. Put $Y_i := e^{-rS_i} V_0(X_{S_i})$ and $Q_i := Y_{i \wedge \iota^*_m}$. By analogous computations to the proof of \Cref{Theorem: FiniteHorizon} ($G_{k-1-i}$ replaced by $G_\infty = \mathcal{R}^n V_0$ and $A_{k-1-i}$ by $\mathcal{C}$), using the relations of \Cref{Theorem: InfiniteIdentification}, we get that $(Q_i)_{i \geq 0}$ is an $\mathbb{F}_S$-martingale and $\mathbb{E}_x Q_0 = \mathcal{R}^m V_0(x) = V_m(x)$.

    Since $S_{i \wedge \iota^*_m} \in \mathcal{T}_m$, \Cref{Lemma: UniformIntegrability}(ii) shows that $(Q_i)$ is uniformly integrable. Hence $Q_i \to Q_\infty$ in $L^1$ and $V_m(x) = \mathbb{E}_x Q_\infty$. On $\{\iota^*_m < \infty\}$ we have $Q_\infty = e^{-r\tau^*_m} V_0(X_{\tau^*_m}) = e^{-r \tau^*_m} g(X_{\tau^*_m})$, because $V_0 = g$ on $\mathcal{S}$. On $\{\iota^*_m = \infty\}$, Fatou's lemma and \Cref{Lemma: UniformIntegrability}(i) give
    \begin{equation*}
        \mathbb{E}_x \big[ Q_\infty \mathbbm{1}_{\{\iota^*_m = \infty\}} \big]
        \leq \liminf_{i \to \infty} \mathbb{E}_x [Y_i] = \lim_{i \to \infty} \mathcal{R}^{m+ni} V_0(x) = 0.
    \end{equation*}
    Thus, $Q_\infty = 0$ a.s. on $\{\iota^*_m = \infty \}$, and it coincides with the payoff for $\{\tau^*_m = \infty\}$ by \eqref{Eq: Convention}. Therefore $V_m(x) = \mathbb{E}_x[e^{-r\tau^*_m} g(X_{\tau^*_m})]$.
\end{proof}

Finally, the recursion $V_{m+1} = \mathcal{R}V_m$ of \Cref{Theorem: InfiniteIdentification} has a differential form that will be used in \Cref{Subsec: EPOST}.

\begin{corollary} \label{Cor: InfinitePDE}
    Let $m \in \{0,1, \ldots, n-1\}$ and suppose that $V_m$ is continuous. Then $V_{m+1} \in \mathcal{D}(\mathcal{A})$ and
    \begin{equation} \label{Eq: InfinitePDE}
        (\mathcal{A} - (r+\lambda))V_{m+1} = -\lambda V_m .
    \end{equation}
    In particular, for $m = 0$, we have
    \begin{equation*}
        (\mathcal{A} - (r+\lambda))V_{1} = -\lambda (g \vee V_n)
        = \begin{cases}
            -\lambda\,g, & \text{on } \mathcal{S}, \\
            -\lambda\,V_n, & \text{on } \mathcal{C}.
        \end{cases}
    \end{equation*}
\end{corollary}

\begin{proof}
    Let $m \in \{0, \dots, n-1\}$. By \Cref{Theorem: InfiniteIdentification}, $V_{m+1} = \mathcal{R}V_m$ and $V_m \in \mathcal{B}_h$. Since $V_m$ is continuous, \Cref{Lemma: ResolventProp}(iv) yields $(\mathcal{A} -(r+\lambda)) V_{m+1} = (\mathcal{A} -(r+\lambda)) \mathcal{R}V_m = -\lambda V_m.$ The claim for $m=0$ then follows from \Cref{Theorem: InfiniteIdentification} and \Cref{Cor: Regions}.
\end{proof}

\subsection{Numerical algorithm} \label{Subsec: EPOST} 

In this subsection we study the numerical solution of the problem \eqref{Eq: Vm} for time-homogeneous diffusion dynamics. To this end, we assume that the state process $X$ is given as a unique strong solution of the stochastic differential equation
\begin{equation} \label{Eq: Sde}
    dX_t = \mu(X_t)\,dt + \sigma(X_t)\,dW_t, \quad X_0 = x \in \mathbb{R}^d,
\end{equation}
where $\mu: \mathbb{R}^d \to \mathbb{R}^d$, $\sigma: \mathbb{R}^d \to \mathbb{R}^{d \times d'}$, and $W = (W_t)_{t \geq 0}$ is a $d'$-dimensional standard Brownian motion independent of $N$. We know from the literature, see, e.g., \cite[Thm. 5.2.1]{OksendalSDE}, that such a solution exists when the coefficients $\mu$ and $\sigma$ satisfy the standard Lipschitz-continuity and linear growth conditions. We point out that the Lipschitz or linear growth conditions are not needed in the following analysis. Therefore our analysis holds also for non-Lipschitz cases such as CIR-processes.

We write $\mathcal{A}$ for the differential generator of $X$, acting on $f \in C^2(\mathbb{R}^d)$ as
\begin{equation*}
    (\mathcal{A}f)(x) = \sum_{i=1}^{d} \mu_i(x) \partial_i f(x) + \frac{1}{2}\sum_{i,j=1}^{d} \left( \sigma\sigma^{\top} \right)_{ij}(x) \partial_{ij} f(x).
\end{equation*}

Following \Cref{Cor: InfinitePDE}, we turn the recursions of \Cref{Section: FiniteHorizon} into an algorithm for solving the problem numerically. Our approach generalizes the POST algorithm of \cite{Lange2020}, which considers the Poisson-constrained problem $n = 1$. We define
\begin{equation} \label{Eq: Lop}
    \mathcal{L} := (r+\lambda)I - \mathcal{A}, \quad
    q := \frac{\lambda}{\lambda+r} \in (0,1),
\end{equation}
so that $\mathcal{R} = \lambda\,\mathcal{L}^{-1}$ by \Cref{Lemma: ResolventProp}(iv). 

By \Cref{Cor: Recursion} the finite-horizon values satisfy $V_{m,k} = \mathcal{R}V_{m-1,k}$ for $m \in \{1,\dots,n\}$ and
$V_{0,k} = g \vee V_{n,k-1}$. Using \eqref{Eq: Lop} these formulas read as
\begin{equation} \label{Eq: EPOSTpde}
    \mathcal{L}V_{m,k} = \lambda V_{m-1,k}, \quad m \in \{1,\dots,n\}, \quad V_{0,k} = g \vee V_{n,k-1} .
\end{equation}
One Erlang cycle for the problem (from $k-1$ to $k$) therefore corresponds to $n$ solves of the linear equation \eqref{Eq: EPOSTpde} and taking a maximum against the payoff. Starting from $V_{0,0} = g$, we can thus produce the values $V_{n,0}, V_{n,1}, \dots$ of each Erlang cycle. 

By \Cref{Lemma: HorizonConvergence} we have $V_{m,k} \uparrow V_m$ as $k \to \infty$. Furthermore, the sets $A_k = \{x \in \mathbb{R}^d: g(x) < V_{n,k}(x) \}$ defined in \eqref{Eq: Ak} will increase to the continuation region $\mathcal{C}$ by \Cref{Lemma: ContinuationSets}(ii) and \Cref{Cor: Regions}. Hence the algorithm approximates both the value functions and the optimal stopping rule of \Cref{Theorem: OptimalRule}.

The next lemma and the following theorem give theoretical guarantees for the rate of convergence of the algorithm. Similar to \cite[Theorem 2]{Lange2020}, the rate of convergence is geometric in the length of the horizon $k$. To show this, we let $\rho \in [0,r)$ and define
\[
    q_\rho := \frac{\lambda}{\lambda + r - \rho} \in (0,1), \quad (\mathcal{E}_\rho f)(x) := \sup_{t  \geq  0} \mathbb{E}_x \big[ e^{-\rho t} f(X_t) \big], \quad C_\rho(x) := \mathcal{E}_\rho \big( (\mathcal{R}^n g - g)^+ \big)(x).
\]
\begin{lemma} \label{Lemma: Contraction}
    Let $\rho \in [0,r)$ and let $f \geq 0$ be Borel. Then, for every $x$,
    \[
        f(x) \leq (\mathcal{E}_\rho f)(x) \quad \text{ and } \quad  \mathcal{E}_\rho (\mathcal{R} f)(x) \leq  q_\rho (\mathcal{E}_\rho f)(x).
    \]
    Consequently, $\mathcal{E}_\rho (\mathcal{R} ^j f) \leq q_\rho^{j} \mathcal{E}_\rho  f$ for every $j \in \mathbb{N}_0$.
\end{lemma}
\begin{proof}
    The first inequality follows from
    \begin{equation*}
        (\mathcal{E}_\rho f)(x) = \sup_{t  \geq  0} \mathbb{E}_x \big[ e^{-\rho t} f(X_t) \big] \geq \mathbb{E}_x \big[ e^{-\rho \cdot 0} f(X_0) \big] = f(x).
    \end{equation*}
    To prove the second inequality we fix $t \geq 0$ and find 
    \begin{equation*}
        \begin{aligned}
            & \mathbb{E}_x \big[ e^{-\rho t}(\mathcal{R} f)(X_t) \big]
            =  \mathbb{E}_x \left[ e^{-\rho t} \lambda \, \mathbb{E}_{X_t} \left[ \int_0^\infty e^{-(\lambda+r)u} f(X_{u}) \, du \right] \right] \\
            & = \lambda \int_0^\infty e^{-(\lambda+r-\rho)u} \mathbb{E} _x \big[ e^{-\rho(t+u)} f(X_{t+u}) \big] \, du \leq \lambda \int_0^\infty e^{-(\lambda+r-\rho)u} \, du \, (\mathcal{E}_\rho f)(x) = q_\rho \,(\mathcal{E}_\rho f)(x),
        \end{aligned}
    \end{equation*}
    where the second equality follows by Tonelli and the Markov property. Taking the supremum over $t$ proves the claim. The last claim follows by induction.
\end{proof}

\begin{theorem} \label{Theorem: RateOfConvergence}
    Let $\rho \in [0,r)$ and let $x$ be such that $C_\rho(x)< \infty$. Then for all $m \in \{ 0, 1, \dots, n \}$ and $k \in \mathbb{N}_0$,
    \begin{equation*}
        0 \leq  V_m(x)-V_{m,k}(x) \leq \frac{C_\rho(x)}{1-q_\rho^{n}} \, q_\rho^{m+nk}.
    \end{equation*}
    In particular
    \begin{equation*}
        0 \leq V_n(x) - V_{n,k}(x) \leq C_\rho(x) \, \frac{q_\rho^{n(k+1)}}{1-q_\rho^{n}}.
    \end{equation*}
\end{theorem}

\begin{proof}
    The lower bound $0 \leq V_m(x) - V_{m,k}(x)$ is \Cref{Lemma: HorizonMonotone}. For the upper bound we proceed in three steps.

    \noindent
    \emph{Step 1: the increments.} Let $D_k := V_{0,k+1} - V_{0,k}$ for $k \in \mathbb{N}_0$. Then $D_k \geq 0$ by \Cref{Lemma: HorizonMonotone}, and each $D_k$ is finite because $V_{0,k} \leq \|g\|_h \, h$. By \Cref{Theorem: FiniteHorizon} and \Cref{Cor: Recursion}, $V_{0,k} = g \vee G_{k-1}$ and $G_k = V_{n,k} = \mathcal{R} ^n \,V_{0,k}$, with $G_{-1} = 0$. Hence $D_0 = (g \vee \mathcal{R}^n g) - g = (\mathcal{R}^n g - g)^+.$ Since $G_{k+1} \geq  G_k$,
    \begin{equation*}
        D_{k+1} = (g \vee G_{k+1}) - (g \vee G_k) \leq G_{k+1} - G_k = \mathcal{R}^n (V_{0,k+1} - V_{0,k}) = \mathcal{R}^n D_k .
    \end{equation*}

    \noindent
    \emph{Step 2: geometric decay.} Step 1 and Lemma~\ref{Lemma: Contraction} give 
    \begin{equation*}
        \mathcal{E}_\rho  D_{k+1}(x) \leq \mathcal{E}_\rho  (\mathcal{R}^n D_k)(x) \leq q_\rho^{n} \, \mathcal{E}_\rho  D_k(x).
    \end{equation*} 
    By induction, $\mathcal{E}_\rho  D_k(x) \leq  q_\rho^{nk} \, \mathcal{E}_\rho  D_0(x)=q_\rho^{nk} \, C_\rho(x).$

    \noindent
    \emph{Step 3: summation.} In \Cref{Lemma: HorizonConvergence} we have shown that  $V_{0,l} \uparrow V_0$, so $V_0 - V_{0,k} = \sum_{j \geq k} D_j$. By \Cref{Theorem: FiniteHorizon} and \Cref{Theorem: InfiniteIdentification}, $V_m = \mathcal{R}^m V_0$ and $V_{m,k} = \mathcal{R}^m V_{0,k}$. Monotone convergence (\Cref{Lemma: ResolventProp}(ii)) and \Cref{Lemma: Contraction} then give
    \begin{equation*}
    V_m(x) - V_{m,k}(x) = \sum_{j \geq  k}(\mathcal{R}^m D_j)(x) \leq \sum_{j \geq  k} \mathcal{E}_\rho (\mathcal{R}^m D_j)(x) \leq \sum_{j \geq k} q_\rho^{m} \, \mathcal{E}_\rho  D_j(x) \leq C_\rho(x) \sum_{j \geq k}q_\rho^{m+nj}.
    \end{equation*}
    The main claim follows since the geometric series above equals $q_\rho^{m + nk}/(1 - q_\rho^{n})$. Taking $m = n$ gives the last statement.
\end{proof}

\begin{corollary} \label{Corr: Rate}
    Each of the following conditions implies the assumption $C_{\rho}(x) < \infty$ of Theorem~\ref{Theorem: RateOfConvergence}.
    \begin{enumerate}[\rm (a)]
        \item \emph{Bounded payoff.} If $g$ is bounded, then $C_0 \leq  q^n \sup g$, and
        \begin{equation*}
            0 \leq  V_m - V_{m,k} \leq \frac{\sup g}{1-q^n} \, q^{m+n(k+1)}.
        \end{equation*}
        \item \emph{Generator condition.} Suppose there are $\rho \in [0,r)$ and $w \in C^2(\mathbb{R}^d)$ with $w \geq 0$ such that $\mathcal{A}  w \leq \rho \, w$ and $g \leq w$.
        Then $C_\rho \leq  q_\rho^{n} \, w$, and
        \begin{equation*}
            0 \leq  V_m - V_{m,k} \leq \frac{ w}{1 - q_\rho^{n}}\, q_\rho^{m+n(k+1)}.
        \end{equation*}
        \item \emph{Smooth payoff.} Let $\varphi(y) := \sup_{s \geq 0} \mathbb{E}_y\big[e^{-rs} (\mathcal{A} - r) g(X_s) \big]$ and $\tilde{C}(x):=\sup_{t \geq 0}\mathbb{E}_x\big[\varphi^+ (X_t)\big]$. Suppose $g \in C^2(\mathbb{R}^d)$, $(\mathcal{A}-r)g \in \mathcal{L}^1_r$, $\tilde{C}(x) < \infty$, and $\mathbb{E}_x[\sup_{s \leq t} g(X_s)] < \infty$ for all $t \geq 0$.   Then $C_0 \leq \frac{n}{\lambda} \tilde C$, and
        \begin{equation*}
            0 \leq V_m - V_{m,k} \leq \frac{n \, \tilde C}{\lambda(1-q^n)} \, q^{m+nk}.
        \end{equation*}
        \end{enumerate}
\end{corollary}

\begin{proof}
    In each case it suffices to bound $C_\rho$ and insert the bound into Theorem~\ref{Theorem: RateOfConvergence}.

    \vspace{0.06cm}
    \noindent
    (a) Since $g \geq 0$, \Cref{Lemma: ResolventProp}(ii)--(iii) gives $(\mathcal{R}^n g - g)^+ \leq \mathcal{R}^n g \leq \mathcal{R}^n (\sup g)=q^n \sup g$. Hence, $C_0 \leq q^n \sup g$.

    \vspace{0.06cm}
    \noindent
    (b) By It\^o's formula,
    \begin{equation*}
        e^{-\rho t}w(X_t)=w(x)+\int_0^te^{-\rho s}(\mathcal{A}  w-\rho w)(X_s)\,ds+\int_0^te^{-\rho s}\nabla w(X_s)^\top\sigma(X_s)\,dW_s .
    \end{equation*}
    The first integral is nonpositive, so $e^{-\rho t}w(X_t)$ is a nonnegative local supermartingale, and thus a supermartingale. Therefore, using $\mathbb{E} _x[e^{-\rho t}w(X_t)] \leq  w(x)$ for all $t$ and $x$, we get 
    \begin{equation*}
        \mathcal{R} w(x) = \lambda\int_0^\infty e^{-(\lambda + r - \rho)u}\mathbb{E} _x[e^{-\rho u}w(X_u)] \, du \leq q_\rho w(x).
    \end{equation*} 
    Since $g \leq w$, we finally have $(\mathcal{R}^n g - g)^+ \leq \mathcal{R}^n g \leq \mathcal{R}^n w \leq q_\rho^{n} w$, which implies that $C_\rho \leq  q_\rho^{n} \mathcal{E}_\rho w \leq q_\rho^{n}w$.

    \vspace{0.06cm}
    \noindent
    (c) Since $T_n$ has the density $p_{T_n}$ and it is independent of $X$, we have by  \Cref{Lemma: ResolventProp}(i)
    \begin{equation*}
        (\mathcal R^n g)(y)=\mathbb{E}_y \big[e^{-rT_n} g(X_{T_n})\big] = \int_0^\infty p_{T_n}(t) \, \mathbb{E}_y \big[e^{-rt} g(X_t) \big] \, dt .
    \end{equation*}
    Then applying Dynkin's formula gives 
    \begin{align*}
        (\mathcal R^n g)(y) - g(y)
        = \int_0^\infty p_{T_n}(t) \int_0^t \mathbb{E}_y \big[e^{-ru}(\mathcal{A}-r) g(X_u)\big] \, du \, dt .
    \end{align*}
    Changing the order of integration over $\{0 \leq u \leq t\}$ and using
    $\int_u^\infty p_{T_n}(t) \, dt = \mathbb P(T_n > u)$ we get
    \begin{equation*}
    \begin{aligned}
        \int_0^\infty p_{T_n}(t) \int_0^t \mathbb{E}_y \big[e^{-ru}(\mathcal{A}-r)g(X_u)\big] \, du \, dt
        & =\int_0^\infty \mathbb{E}_y \big[e^{-ru}(\mathcal{A}-r)g(X_u) \big] \int_u^\infty p_{T_n}(t) \, dt \, du \\
        & =\int_0^\infty\mathbb P(T_n>u)\, \mathbb{E}_y \big[e^{-ru}(\mathcal{A}-r)g(X_u)\big] \, du.
    \end{aligned}
    \end{equation*}
    Since $\mathbb{E}_y \big[e^{-ru}(\mathcal{A}-r)g(X_u)\big] \leq \varphi(y)$ and $\int_0^\infty \mathbb{P}(T_n > u) \, du = \mathbb{E}[T_n] = n/\lambda$, we get 
    \begin{equation} \label{Eq: R-gTilde}
        (\mathcal{R}^n g - g)(y) \leq \frac{n}{\lambda} \varphi(y).
    \end{equation}
    Using \eqref{Eq: R-gTilde} we finally get
    \begin{equation*}
        \mathbb{E}_x\big[(\mathcal R^n g - g)^+(X_t)\big] \leq \frac{n}{\lambda} \, \mathbb{E}_x \big[\varphi^+(X_t)\big] \leq \frac{n}{\lambda} \, \sup_{s \geq 0} \mathbb{E}_x\big[\varphi^+(X_s) \big]=\frac{n}{\lambda} \, \tilde{C}(x).
    \end{equation*}
    Taking the supremum over $t \geq 0$ yields the claim.
\end{proof}

\begin{remark}\label{Remark: Lange}
Taking $n=1$ and $m=n$ in \Cref{Corr: Rate}(c) gives
\[
    0 \leq V_1(x)-V_{1,k}(x) \leq \frac{\tilde C(x)}{r} \, q^{k}, \quad k \in \mathbb{N}_0.
\]
This is the same bound as in \cite[Theorem 2]{Lange2020} for a problem without running payoff.
\end{remark}

To utilize the approach in \eqref{Eq: EPOSTpde} we follow \cite{Lange2020}. We restrict the state to a bounded grid and replace $\mathcal{A}$ by a finite-difference matrix $\mathbf{A}$. Then equation \eqref{Eq: EPOSTpde} can be given in the vectorized form $[(r+\lambda) \mathbf{I}-\mathbf{A}] \mathbf{v}_{m,k}=\lambda\mathbf{v}_{m-1,k},$ where $\mathbf{I}$ is the identity matrix and $\mathbf{v}_{0,k} = \mathbf{g}\vee\mathbf{v}_{n,k-1}$ is calculated componentwise. When $\mathbf{A}$ has nonnegative off-diagonal entries and nonpositive row sums, the matrix $\lambda[(r+\lambda)\mathbf{I}-\mathbf{A}]^{-1}$ is nonnegative and has row sums that are at most $q$. Thus, the iterates again increase in $k$ and converge geometrically. Such a matrix can be obtained with a finite-difference scheme described in detail in \cite{Lange2020}.

\section{Erlangization of exercise opportunities} \label{Section: Erlangization}

In many applications, exercise opportunities arise at fixed intervals instead of randomly. However, the fixed-interval problem is time-dependent and thus hard to treat directly. In this section we show that randomization through the Erlang problem approximates the fixed-interval problem. Intuitively, the idea is to consider the Erlang problem and take $\lambda = \lambda_n := n /t_0$, where $t_0$ will be the length of the fixed intervals. In this case the gaps between consecutive opportunities have mean $t_0$ and variance $t_0^2/n$. Hence, taking $n \to \infty$ should correspond to fixed stopping opportunities at $t_0, 2t_0, \ldots$. 

More precisely, let $s \in [0, t_0]$ and consider an agent who has the stopping opportunities at times $s, s+t_0, s+2t_0, \dots$. Then the value functions for infinite and finite horizon problems are 
\begin{equation*}
    \overline{V}_s(x) := \sup_{\tau \in \overline{\mathcal T}_s} \mathbb E_x \big[e^{-r\tau} g(X_\tau)\big],  \quad \overline{V}_{s,k}(x) := \sup_{\tau \in \overline{\mathcal{T}}_{s,k}} \mathbb{E}_x \big[ e^{-r\tau} g(X_\tau) \big], \quad k \in \mathbb{N}_0,
\end{equation*}
where
\begin{align*}
    \overline{\mathcal{T}}_s &:= \big\{ \tau \in \mathcal{T} : \tau(\omega) \in \{ s + it_0 : i \in \mathbb{N}_0 \} \cup \{\infty\} \text{ for every } \omega \in \Omega \big\}, \\
    \overline{\mathcal{T}}_{s,k} &:= \big\{ \tau \in \mathcal{T} : \tau(\omega) \in \{ s + it_0 : i \in \{0,1,\dots,k\} \} \cup \{\infty\} \text{ for every } \omega \in \Omega \big\}.
\end{align*}
The value functions $\overline{V}_{t_0}$ and $\overline{V}_{s,k}$ are then analogous to $V_n$ and $V_{m,k}$, respectively. Naturally one period in this case corresponds to applying the operator $(\overline{P} f)(x) := e^{-rt_0} (P_{t_0} f)(x) = e^{-r t_0} \mathbb{E}_x[f(X_{t_0})]$ and similar to \eqref{Eq: Gk} we define
\begin{equation*}
    \overline{G}_{-1} := 0, \quad \overline{G}_k := \overline{P}\big( g \vee \overline{G}_{k-1} \big), \quad k \in \mathbb{N}_0.
\end{equation*}
In this section we also denote $V^{(n)}_m$, $V^{(n)}_{m,k}$, $G^{(n)}_k$ and $\mathcal{R}_n$ for $V_m$, $V_{m,k}$, $G_k$ and $\mathcal{R}$ from previous sections to emphasize the dependency on $n$ as we will have $\lambda = \lambda_n$. Since our \Cref{Ass:Feller} and \Cref{Ass: Payoff} do not involve the rate $\lambda$, and \Cref{Ass: Nontrivial} is only used to guarantee the non-emptiness of the continuation region, the relevant results of \Cref{Section: FiniteHorizon} and \Cref{Section: InfiniteHorizon} remain unchanged. 

The following lemma is the fixed-interval analogue of \Cref{Theorem: FiniteHorizon}.

\begin{lemma} \label{Lemma: Periodic}
    Let $s \in [0,t_0]$ and $k \in \mathbb{N}_0$. Then $\overline{V}_{s,k} = e^{-rs} P_s\big( g \vee \overline{G}_{k-1} \big)$.
\end{lemma}

\begin{proof}
    The proof follows the same steps as \Cref{Theorem: FiniteHorizon}. By \Cref{Ass: Payoff}(i) $\overline{P} h = h$, so $\|\overline{P} f\|_h \leq \|f\|_h$. Thus by induction $0 \leq \overline{G}_k \leq \|g\|_h \, h$.

    Fix $k \in \mathbb{N}_0$, let $S_i := s + it_0$ for $i \in \{0, 1, \dots, k \}$, and define
    \begin{equation*}
        Y_i := e^{-rS_i} \big( g \vee \overline{G}_{k-1-i} \big)(X_{S_i}), \qquad
        \overline{A}_j := \big\{ x \in \mathbb{R}^d : g(x) < \overline{G}_j(x) \big\}, \quad \overline{A}_{-1} := \varnothing .
    \end{equation*}
    For $i \leq k-1$, the Markov property yields
    \begin{equation} \label{Eq: Yfixed}
        \mathbb{E}_x \big[ Y_{i+1} \mid \mathcal{F}_{S_i} \big]
        = e^{-rS_i} \, \overline{P}\big( g \vee \overline{G}_{k-2-i} \big)(X_{S_i})
        = e^{-rS_i} \, \overline{G}_{k-1-i}(X_{S_i}) \leq Y_i.
    \end{equation}
    On $\{ X_{S_i} \in \overline{A}_{k-1-i} \}$, we have equality in \eqref{Eq: Yfixed}. Furthermore, $0 \leq Y_i \leq \|g\|_h \, e^{-rS_i} h(X_{S_i})$. Hence $(Y_i)$ is a supermartingale and the process stopped at $\iota := \inf\{ i \in \{0,1,\dots,k\} : X_{S_i} \notin \overline{A}_{k-1-i} \} \leq k$ is a martingale. Finally, optional stopping gives $\mathbb{E}_x[e^{-r\tau} g(X_\tau)] \leq \mathbb{E}_x[Y_0]$, which holds as an equality for $\tau = S_\iota$. As $\mathbb{E}_x[Y_0] = e^{-rs} P_s( g \vee \overline{G}_{k-1})(x)$, this completes the proof.
\end{proof}

For the rest of this section, we assume that the state $X$ is a diffusion and evolves according to \eqref{Eq: Sde}. We denote by $X^x$ the solution to \eqref{Eq: Sde} when $X^x_0 = x$. We further require that these solutions are jointly continuous in probability in the time and the initial state.

\begin{assumption} \label{Ass: FlowContinuity}
    We assume that $X^{x_j}_{t_j} \to X^x_t$ in probability whenever $(t_j, x_j) \to (t,x)$ in $[0,\infty) \times \mathbb{R}^d$.
\end{assumption}

\begin{proposition} \label{Prop: OneCycle}
    Suppose that \Cref{Ass: FlowContinuity} holds true. Let $x_n \to x$ in $\mathbb{R}^d$ and for Borel functions $f_n, f : \mathbb{R}^d \to \mathbb{R}_+$ with $\sup_n \|f_n\|_h < \infty$ let $f_n(y_n) \to f(y)$ whenever $y_n \to y$. Finally, let $m_n \in \{0, 1, \dots, n\}$ be such that $m_n/n \to s/t_0$ for some $s \in [0,t_0]$. Then
    \begin{equation*}
        (\mathcal{R}_n^{m_n} f_n)(x_n) \longrightarrow e^{-rs} (P_s f)(x) \quad \text{as } n \to \infty .
    \end{equation*}
\end{proposition}

\begin{proof}
    Let $\xi_n \sim \Erlang(m_n, n/t_0)$ (with $\xi_n := 0$ when $m_n = 0$) be independent of $W$ driving the diffusion in \eqref{Eq: Sde}. Then $\mathbb{E}[\xi_n] = m_n t_0/n \to s$ and $\Var(\xi_n) = m_n t_0^2/n^2 \leq t_0^2/n \to 0$. Thus $\xi_n$ converges to $s$ in probability by Chebyshev's inequality. Denote $Z_n := e^{-r\xi_n} f_n(X^{x_n}_{\xi_n})$. \Cref{Lemma: ResolventProp}(i) then implies $(\mathcal{R}_n^{m_n} f_n)(x_n) = \mathbb{E}[Z_n]$. To complete the proof, it suffices to show that every subsequence has a further subsequence so that $\mathbb{E}[Z_n] \to e^{-rs}(P_s f)(x)$. Hence we fix a subsequence. Since $\xi_n \to s$ in probability (also along this subsequence), it has a further subsequence along which $\xi_n \to s$ almost surely. Thus, we may assume below after relabeling that $\xi_n \to s$ almost surely.

    Let $\varepsilon > 0$ and $\psi_n(t) := \mathbb{P}(|X^{x_n}_t - X^x_s| > \varepsilon)$. Since $\xi_n$ and $W$ are independent, $\mathbb{P}(|X^{x_n}_{\xi_n} - X^x_s| > \varepsilon) = \mathbb{E}[\psi_n(\xi_n)]$, which converges to zero by \Cref{Ass: FlowContinuity} and dominated convergence. Passing to a further subsequence, we get that $X^{x_n}_{\xi_n} \to X^x_s$ almost surely. As $f_n(y_n) \to f(y)$ whenever $y_n \to y$, and $h$ is continuous, we get
    \begin{equation*}
        Z_n \longrightarrow Z := e^{-rs} f(X^x_s), \quad
        e^{-r\xi_n} h\big( X^{x_n}_{\xi_n} \big) \longrightarrow e^{-rs} h(X^x_s)
    \end{equation*}
    almost surely. By definition of the norm $\| \cdot \|_h$ we have
    \begin{equation*}
        |Z_n| = e^{-r\xi_n} |f_n(X^{x_n}_{\xi_n})| \leq \sup_n \|f_n\|_h \, e^{-r\xi_n} h(X^{x_n}_{\xi_n}),
    \end{equation*}
    which implies $\sup_n \|f_n\|_h \, e^{-r\xi_n} h \big( X^{x_n}_{\xi_n}  \big) \pm Z_n \geq 0.$

    Since $\xi_n$ is independent of $W$, \Cref{Ass: Payoff}(i) gives $\mathbb{E}[e^{-r\xi_n} h(X^{x_n}_{\xi_n})] = h(x_n) \to h(x) = \mathbb{E}[e^{-rs} h(X^x_s)]$. Hence, applying Fatou's lemma separately to $+$ and $-$ signs yields
    \begin{equation*}
        \mathbb{E}[Z] \leq \liminf_n \mathbb{E}[Z_n] \quad \text{and} \quad \limsup_n \mathbb{E}[Z_n] \leq \mathbb{E}[Z],
    \end{equation*}
    respectively. Hence $\mathbb{E}[Z_n] \to \mathbb{E}[Z] = e^{-rs}(P_s f)(x)$ along the subsequence. Since this subsequence was arbitrary, this completes the proof.
\end{proof}

\begin{theorem} \label{Theorem: Erlangization}
    Suppose that \Cref{Ass: FlowContinuity} holds true and that, for every $x \in \mathbb{R}^d$,
    \begin{equation*}
        \mathbb{E}_x\Big[ \sup_{t \geq 0} e^{-rt} g(X_t) \Big] < \infty
        \quad \text{and} \quad
        \lim_{t \to \infty} e^{-rt} g(X_t) = 0 \quad \mathbb{P}_x\text{-a.s.}
    \end{equation*}
    Let $m_n \in \{0, 1, \dots, n\}$ be such that $m_n/n \to s/t_0$ for some $s \in [0,t_0]$. Then for every $x \in \mathbb{R}^d$
    \begin{equation*}
        V^{(n)}_{m_n}(x) \longrightarrow \overline{V}_s(x) \quad \text{as } n \to \infty.
    \end{equation*}
    In particular, $V^{(n)}_n \to \overline{V}_{t_0}$.
\end{theorem}

\begin{proof}
    We split the proof into the following three steps.

    \smallskip
    {\it Step 1.}
    Let $x_n \to x$ as $n \to \infty$. We show by induction that for every $k \geq -1$ it holds that $G^{(n)}_k(x_n) \to \overline{G}_k(x)$ as $n \to \infty$. For $k = -1$ all of these functions are identically zero. Suppose that the claim holds for $k-1$. Let $f_n := g \vee G^{(n)}_{k-1}$ and $f := g \vee \overline{G}_{k-1}$. Since $g$ is continuous, the induction hypothesis implies $f_n(y_n) \to f(y)$ as $y_n \to y$, and by \Cref{Lemma: ContinuationSets}(i) $\|f_n\|_h \leq \|g\|_h$. Since by \eqref{Eq: Gk} $G^{(n)}_k = \mathcal{R}_n^n f_n$ and $\overline{G}_k = \overline{P} f$, \Cref{Prop: OneCycle} proves the claim for $k$. Furthermore, \Cref{Theorem: FiniteHorizon} and \Cref{Lemma: Periodic} give $V^{(n)}_{m_n,k} = \mathcal{R}_n^{m_n} f_n$ and $\overline{V}_{s,k} = e^{-rs} P_s f$, so that \Cref{Prop: OneCycle} gives
    \begin{equation} \label{Eq: FiniteHorizonLimit}
        V^{(n)}_{m_n,k}(x) \longrightarrow \overline{V}_{s,k}(x) \quad \text{as } n \to \infty, \quad k \in \mathbb{N}_0 .
    \end{equation}

    \smallskip
    {\it Step 2.} 
    Fix $x \in \mathbb{R}^d$ and denote $\Gamma_t := \sup_{u \geq t} e^{-ru} g(X_u)$. By our assumptions, $\mathbb{E}_x[\Gamma_t]$ is finite and non-increasing in $t$, and by dominated convergence $\mathbb{E}_x[\Gamma_t] \to 0$ as $t \to \infty$. Let $\tau \in \mathcal{T}_{m_n}$. As in the proof of \Cref{Lemma: HorizonConvergence}, $\tau \wedge T_{m_n+kn} \in \mathcal{T}_{m_n,k}$ and $V^{(n)}_{m_n,k}(x) \geq \mathbb{E}_x[e^{-r\tau} g(X_\tau) \mathbbm{1}_{\{\tau \leq T_{m_n+kn}\}}]$. Since $\tau \geq T_{m_n+(k+1)n}$ on the event $\{\tau > T_{m_n+kn}\}$, we have
    \begin{equation*}
    \begin{aligned}
        \mathbb{E}_x[e^{-r\tau} g(X_\tau)] & = \mathbb{E}_x[e^{-r\tau} g(X_\tau) \mathbbm{1}(\tau \leq T_{m_n+kn}) + e^{-r\tau} g(X_\tau) \mathbbm{1}(\tau > T_{m_n+kn})] \\
        & \leq V^{(n)}_{m_n,k}(x) + \mathbb{E}_x \Big[\sup_{u \geq T_{m_n+(k+1)n} } e^{-ru} g(X_u) \Big].
    \end{aligned}
    \end{equation*}
    Taking the supremum over $\tau$ then gives
    \begin{equation} \label{Eq: TailErlang}
        0 \leq V^{(n)}_{m_n}(x) - V^{(n)}_{m_n,k}(x) \leq \mathbb{E}_x\big[ \Gamma_{T_{m_n+(k+1)n}} \big].
    \end{equation}
    Following very similar steps we get
    \begin{equation} \label{Eq: TailPeriodic}
        0 \leq \overline{V}_s(x) - \overline{V}_{s,k}(x) \leq \mathbb{E}_x\big[ \Gamma_{s+(k+1)t_0} \big] \leq \mathbb{E}_x[\Gamma_{(k+1)t_0}].
    \end{equation}
    As the time $T_{m_n+(k+1)n}$ is $\Erlang(m_n+(k+1)n, n/t_0)$-distributed, its mean is at least $(k+1)t_0$ and variance at most $(k+2) t_0^2$. Consequently, Chebyshev's inequality yields for $t_1 < (k+1) t_0$ that 
    \begin{equation*}
        \mathbb{E}_x\big[ \Gamma_{T_{m_n+(k+1)n}} \big]
        \leq \mathbb{E}_x[\Gamma_{t_1}] + \mathbb{E}_x[\Gamma_0] \, \mathbb{P}\big( T_{m_n+(k+1)n} < t_1 \big)
        \leq \mathbb{E}_x[\Gamma_{t_1}] + \mathbb{E}_x[\Gamma_0] \, \frac{(k+2) t_0^2}{\big( (k+1)t_0 - t_1 \big)^2}.
    \end{equation*}
    Note that this bound does not depend on $n$.

    \smallskip
    {\it Step 3.}
    Let $\varepsilon > 0$. Take $t_1$ such that $\mathbb{E}_x[\Gamma_{t_1}] < \varepsilon$. Then take $k$ such that $(k+1)t_0 > t_1$, $\mathbb{E}_x[\Gamma_0] \, (k+2)t_0^2 < \varepsilon \, ((k+1)t_0 - t_1)^2$ and $\mathbb{E}_x[\Gamma_{(k+1)t_0}] < \varepsilon$. By Step 2 we get
    \begin{equation*}
        \big| V^{(n)}_{m_n}(x) - \overline{V}_s(x) \big| \leq 3\varepsilon + \big| V^{(n)}_{m_n,k}(x) - \overline{V}_{s,k}(x) \big|
    \end{equation*}
    for every $n$. The equation \eqref{Eq: FiniteHorizonLimit} from Step 1 then gives $\limsup_{n} |V^{(n)}_{m_n}(x) - \overline{V}_s(x)| \leq 3 \varepsilon$. Since $\varepsilon$ was arbitrary, the claim follows.
\end{proof}

\section{Illustration: exchange options} \label{Section: Example}

We illustrate our results using exchange options \cite{McDonaldSiegel1986, Wong2008}, see also \cite[Sect.~4.1]{ChristensenIrle2011}. In this case $X = (X^1, X^2)$ is a geometric Brownian motion on $E := (0,\infty)^2$ defined through the SDEs
\begin{equation} \label{Eq: ExampleSde}
    dX^1_t = \mu_1 X^1_t \, dt + \sigma_1 X^1_t \, dB^1_t, \quad
    dX^2_t = \mu_2 X^2_t \, dt + \sigma_2 X^2_t \, dB^2_t,
\end{equation}
where $\mu_1, \mu_2 \in \mathbb{R}$, $\sigma_1, \sigma_2 > 0$, $B^1 := W^1$ and $B^2 := \varrho W^1 + \sqrt{1-\varrho^2} \, W^2$ with $\varrho \in (-1,1)$. Define the payoff as
\begin{equation} \label{Eq: ExamplePayoff}
    g(x) := (x_1 - x_2)^+, \quad x \in E.
\end{equation}
This is the payoff from exchanging the second asset for the first. We assume that the parameters satisfy $\mu_1 < r$. For $\mu_i = r - \delta_i$, this means that the first asset pays a positive yield $\delta_1$.

Define $h_\beta(x) := x_1^\beta x_2^{1-\beta}$, where $\beta \in \mathbb{R}$. A straightforward differentiation gives $\mathcal{A} h_\beta = (r + Q(\beta)) h_\beta$, where $    Q(\beta) := \tfrac12 \hat{\sigma}^2 \beta(\beta-1) + (\mu_1 - \mu_2) \beta + \mu_2 - r,$ and $\hat{\sigma}^2 := \sigma_1^2 - 2\varrho\sigma_1\sigma_2 + \sigma_2^2 > 0$. Since $Q(1) = \mu_1 - r < 0$, $Q$ has two real roots $b < 1 < a$. This is exactly the case (ii) of \cite[Prop.~4.4]{ChristensenIrle2011}, and so the stopping set of the unconstrained problem is $\{ x \in E : x_1/x_2 \geq a/(a-1) \}.$

\begin{lemma} \label{Lemma: ExampleAssumptions}
    Suppose that $\mu_1 < r$. Let $M := (a-1)^{a-1} a^{-a}$ and take $h := h_a$ in \Cref{Ass: Payoff}, and $w := h_1$ and $\rho := \mu_1^+$ in \Cref{Corr: Rate}(b).

    Then \Cref{Ass:Feller}, \Cref{Ass: Payoff}, \Cref{Ass: Nontrivial}, and the conditions of \Cref{Corr: Rate}(b) hold on $E$. Moreover, \Cref{Ass: FlowContinuity} and the conditions of \Cref{Theorem: Erlangization} hold.
\end{lemma}

\begin{proof}
    By Itô's formula, the solution of \eqref{Eq: ExampleSde} is $X^i_t = x_i \exp\big( (\mu_i - \frac12 \sigma_i^2) t + \sigma_i B^i_t \big)$. Hence for every $\omega$ the mapping $(t,x) \mapsto X^x_t$ is continuous. This gives \Cref{Ass: FlowContinuity} and bounded convergence then implies \Cref{Ass:Feller}.

    Denote $L^{\beta}_t := \beta \sigma_1 B^1_t + (1-\beta) \sigma_2 B^2_t$. For $\beta \in \mathbb{R}$, we then have 
    $$
        e^{-rt} h_\beta(X_t) = h_\beta(x) \exp \big( Q(\beta) t + L^\beta_t - \frac12 \Var(L^\beta_t) \big).
    $$ 
    Since $Q(a) = 0$, the process $e^{-rt} h_a(X_t)$ is a $\mathbb{P}_x$-martingale. Then letting $z := x_1/x_2$, we get
    \begin{equation*}
        \frac{g(x)}{h_a(x)} = \frac{(z-1)^+}{z^a} \leq \sup_{z > 1} \frac{z-1}{z^a} = M < \infty,
    \end{equation*}
    where we used that $a > 1$. Clearly, $g$ is also continuous. Moreover, $g \leq h_1$ and $\mathbb{E}_x[e^{-rt} h_1(X_t)] = e^{-(r-\mu_1)t} x_1,$ which yields that $g \in \mathcal{L}^1_r$. Thus \Cref{Ass: Payoff} holds. 
    
    To show that \Cref{Ass: Nontrivial} holds, take any $x$ with $x_1 \leq x_2$. For such $x$ we have $g(x) = 0$. Since $X^1/X^2$ is again a geometric Brownian motion with strictly positive volatility $\hat{\sigma} > 0$, we have $\mathbb{P}_x(X^1_t > X^2_t) > 0$ for every $t > 0$, and thus $\mathbb{E}_x[e^{-rT_n} g(X_{T_n})] > 0 = g(x)$.

    Next, since $h_1 \in C^2(E)$, $\mathcal{A} h_1 = \mu_1 h_1 \leq \mu_1^+ h_1$, and $g \leq h_1$, we find that \Cref{Corr: Rate}(b) can be used.
    
    Lastly, $e^{-rt} g(X_t) \leq e^{-rt} X^1_t = x_1 \exp(\sigma_1 B^1_t - \kappa t),$
    where $\kappa := r - \mu_1 + \frac12 \sigma_1^2$. The supremum over $t \geq 0$ of the Brownian motion with negative drift $\sigma_1 B^1_t - \kappa t$ is exponentially distributed with parameter $\theta := 2 \kappa /\sigma_1^2 = 1 + 2(r-\mu_1)/\sigma_1^2 > 1$, see e.g. \cite[p.~257]{BorodinSalminen}. Hence $\mathbb{E}_x[\sup_{t \geq 0} e^{-rt} g(X_t)] \leq x_1 \, \theta/(\theta-1) < \infty, $
    and $e^{-rt} g(X_t) \to 0$ almost surely. This establishes the conditions in \Cref{Theorem: Erlangization} and completes the proof.
\end{proof}

For the numerical illustration, we take $r = 0.05$, $\mu_1 = 0.02$, $\mu_2 = 0.04$, $\sigma_1 = 0.3$, $\sigma_2 = 0.2$, $\varrho = 0$ and $t_0 = 4$. We discretize $\mathcal{A}$ on a uniform grid with $321$ grid points per axis in logarithmic coordinates $(\log x_1, \log x_2) \in [-4,4]^2$. Since $\varrho = 0$, the resulting matrix $\mathbf{A}$ has nonnegative off-diagonal entries. At the boundaries of the grid we choose the diagonal entries so that the row sums are zero. The Erlang problem is then solved using the vectorized form described in \Cref{Subsec: EPOST}. The iteration over the horizon $k$ is stopped when sufficient accuracy is achieved. For comparison, the unconstrained problem \cite[Prop.~4.4]{ChristensenIrle2011} has the value $V^*(x) = M h_a(x)$ for $x_1/x_2 < a/(a-1)$ and $V^*(x) = g(x)$ otherwise. 

\begin{figure}[ht]
    \centering
    \includegraphics[width=0.8\textwidth]{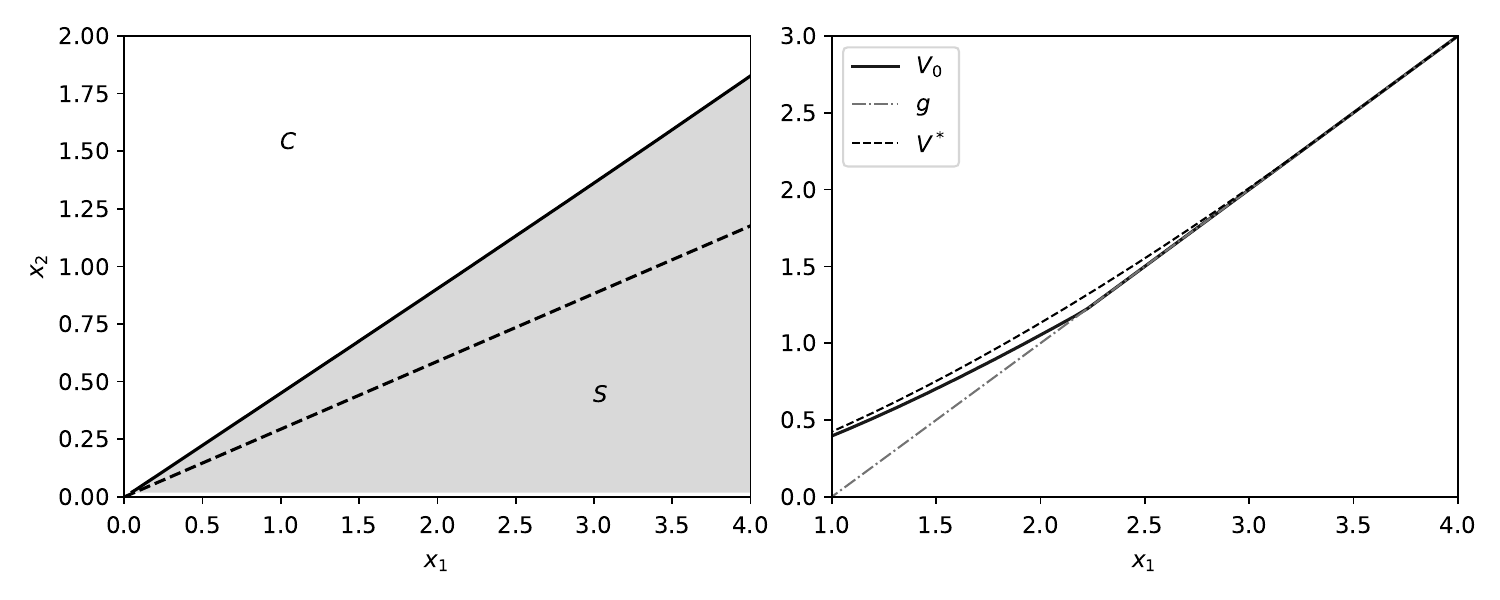}
    \caption{The Erlang problem with $n = 2$ and $\lambda = 1/2$. Left panel: the stopping region $\mathcal{S}$ (shaded), the continuation region $\mathcal{C}$, and the unconstrained stopping boundary $x_1/x_2 = a/(a-1)$ (dashed). Right panel: the value $V_0$ when $x_2 = 1$, the payoff $g$, and the unconstrained value $V^*$.}
    \label{Fig: Erlang}
\end{figure}

\Cref{Fig: Erlang} shows the Erlang problem when the number of phases $n = 2$ and $\lambda = 1/2$. The stopping region $\mathcal{S}$ of \Cref{Cor: Regions} is a cone $\{x \in E : x_1/x_2 \geq c\}$, where $c \approx 2.21$. In this case the unconstrained boundary is $\approx 3.40$. Thus the agent exercises at lower ratios $x_1/x_2$ when opportunities are not readily available. The right panel of \Cref{Fig: Erlang} depicts the value function $V_0$, i.e. the value at a stopping opportunity. In line with \Cref{Cor: Regions}, $V_0 = g$ on $\mathcal{S}$ and $V_0 > g$ on $\mathcal{C}$. Unlike the unconstrained value $V^*$, the value $V_0$ is continuous but not differentiable across the boundary $\partial \mathcal{S}$.

\begin{figure}[ht]
    \centering
    \includegraphics[width=0.8\textwidth]{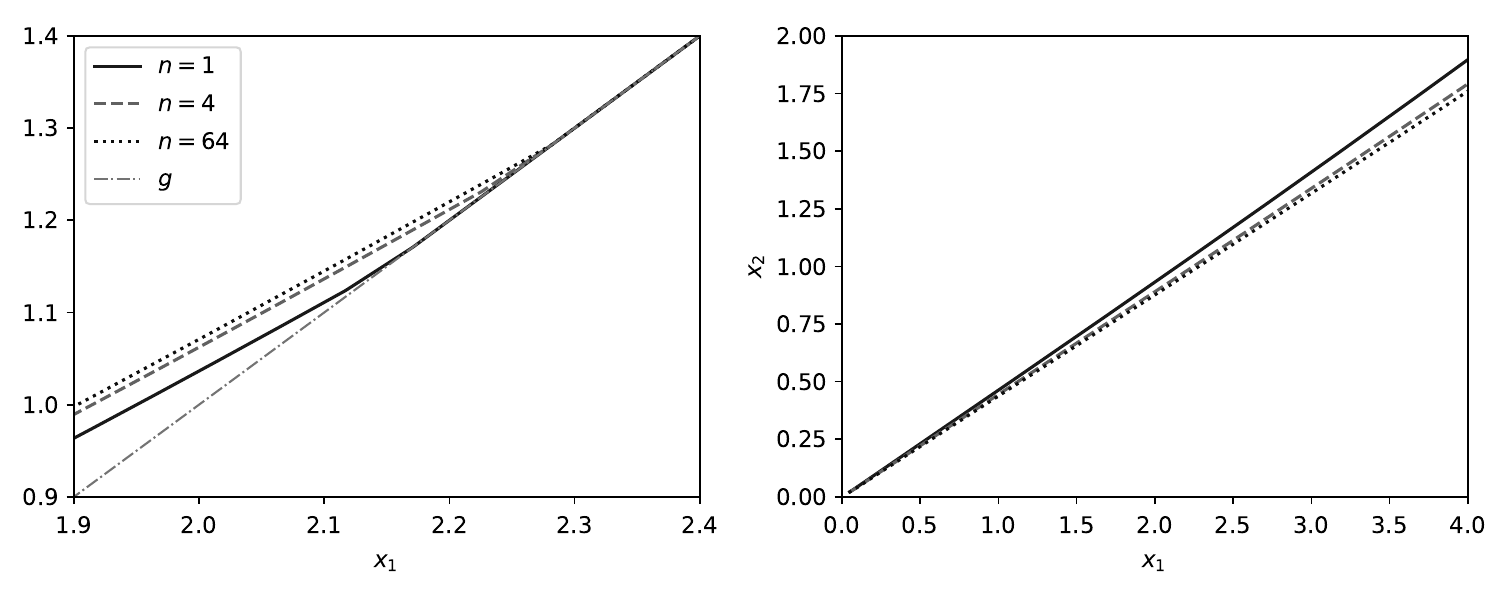}
    \caption{The Erlang problems with $t_0 = 4$ and $\lambda = n/t_0$ for $n \in \{1, 4, 64\}$. Left panel: the values $V^{(n)}_0$ when $x_2 = 1$ near the stopping boundary and the payoff $g$. Right panel: the boundaries of the stopping regions.}
    \label{Fig: Erlangization}
\end{figure}

\Cref{Fig: Erlangization} illustrates \Cref{Theorem: Erlangization}. By taking $\lambda = n/t_0$ and increasing the number of phases $n$, we aim for the fixed time $t_0 = 4$ between the opportunities. The values $V^{(n)}_0$ and the stopping boundaries seem to converge rather quickly: for $n=1$ the boundary is $c \approx 2.14$, whereas for $n = 4$ we get $c \approx 2.25$ and for $n = 64$ we get $c \approx 2.28$. By \Cref{Theorem: Erlangization}, the values converge to the value of the problem where opportunities arrive at the fixed times $0, t_0, 2t_0, \dots$.

\section*{Acknowledgements}

The work of Harto Saarinen was supported by the OP Research Foundation Grant 20240114. The authors are grateful to Jukka Lempa for his helpful comments
and suggested improvements to the contents of this study.

AI was used to assist with the proofs of \Cref{Lemma: UniformIntegrability} and \Cref{Theorem: Erlangization}. It was also used to review the proofs, grammar and code before the submission. The authors carefully checked each suggestion before incorporating it into the paper. The authors assume responsibility for all content.

\bibliographystyle{plain}
\bibliography{refs}

\end{document}